\documentclass[reqno]{amsart}
\usepackage[parfill]{parskip} 
\usepackage{graphicx}
\usepackage{mathabx}
\usepackage{amssymb}
\usepackage{epstopdf}
\usepackage{stmaryrd}
\usepackage{pgf,tikz}
\usetikzlibrary{positioning, arrows.meta}
\usepackage{esint}
\usepackage{mathrsfs} 
\usepackage[english]{babel}
\usepackage{amssymb,
enumerate}
\usepackage{color}
\usepackage[latin1]{inputenc}
\usepackage[T1]{fontenc}
\usepackage{amsfonts}
\usepackage{amssymb}
\usepackage{amsmath}
\usepackage{amsthm}
\usepackage{mathtools}
\usepackage{graphicx,xcolor}
\usepackage{afterpage}
\usepackage[colorlinks=true, linkcolor=red, citecolor=cyan, urlcolor=green]{hyperref} 
\usepackage{bbm}
\usepackage{xcolor}
\usepackage{latexsym}
\usepackage[foot]{amsaddr}

\def\be{\begin{equation}}
\def\ee{\end{equation}}
\def\bea{\begin{eqnarray}}
\def\eea{\end{eqnarray}}
\def\bel{\begin{align}}
\def\el{\end{align}}
\def\nn{\nonumber}

\def\R{\mathbb{R}}
\def\s{\sigma}
\def\a{\alpha}
\def\ve{\varepsilon}
\def\eps{\varepsilon}
\def\e{\varepsilon}
\def\d{\delta}

\def\b{\beta}
\def\D{\Delta}
\def\r{\rho}

\def\Id{\mathbb{I}}

\def\sign{\operatorname{sign}}

\def\N{\mathbb{N}}

\def\Gi{\mathscr G}

\DeclareMathOperator{\cov}{Cov}

\DeclareMathOperator{\Var}{Var}
\DeclareMathOperator{\Ent}{Ent}

\newcommand{\meanv}[1]{\left\langle#1\right\rangle}
\newcommand{\parav}[1]{\left(#1\right)}
\newcommand{\squarev}[1]{\left[#1\right]}
\newcommand{\graffav}[1]{\left\{#1\right\}}
\newcommand{\absv}[1]{\left|#1\right|}

\newcommand{\ls}{\mathrm{LS}}

\newcommand{\nocontentsline}[3]{}
\newcommand{\tocless}[2]{\bgroup\let\addcontentsline=\nocontentsline#1{#2}\egroup}

\DeclareMathSymbol{\leqslant}{\mathalpha}{AMSa}{"36}
\DeclareMathSymbol{\geqslant}{\mathalpha}{AMSa}{"3E}
\DeclareMathSymbol{\eset}{\mathalpha}{AMSb}{"3F}
\renewcommand{\leq}{\;\leqslant\;}
\renewcommand{\geq}{\;\geqslant\;}

\DeclareMathOperator{\Hess}{Hess}

\DeclareMathOperator{\Dev}{Dev}

\DeclareMathOperator{\ch}{ch}

\def\E{\mathbb{E}}

\def\a{\alpha}
\def\e{\varepsilon}
\def\d{\delta}

\def\b{\beta}
\def\D{\Delta}
\def\l{\lambda}
\def\r{\rho}
\def\s{\sigma}

\def\R{\mathbb{R}}

\theoremstyle{plain}

\newtheorem{theorem}{Theorem}[section]
\newtheorem{definition}{Definition}[section]
\newtheorem{lemma}{Lemma}[section]
\newtheorem{proposition}{Proposition}[section]
\newtheorem{corollary}{Corollary}[section]
\theoremstyle{definition}
\newtheorem{remark}{Remark}[section]

\numberwithin{equation}{section}

\definecolor{light}{gray}{.9}

\title[ ]
{Functional inequalities for spin systems via the Hubbard-Stratonovich Transformation}

\author{Giuseppe Genovese$^{1}$}
\address{$^1$Mathematisches Institut, Albert-Ludwigs Universit\"at Freiburg, Ernst-Zermelo-Strasse 1, 
D-79104 Freiburg, Germany.}
\author{Dan Mikulincer$^2$}
\address{$^2$ Department of Mathematics, University of Washington, Seattle, WA 98195, USA} 
\author{Arianna Piana}
\begin{document}
\maketitle

\begin{abstract}
To each Ising measure on the discrete cube we associate a Gibbs measure on Gaussian spins, via an Hubbard-Stratonovich transformation.
 The latter measure, being a Gaussian mixture, is particularly suitable for proving functional inequalities, but to transfer these inequalities back to the original spin model is non-trivial. In this work we establish transfer principles allowing to transfer Poincar{\'e} and logarithmic Sobolev inequalities from the Gaussian spins to the Ising spin model and viceversa. As a consequence, we have a unified framework to re-derive the log-Sobolev inequalities for the gradient and the Glauber Dirichlet forms, assuming the Bauerschmidt-Bodineau high-temperature condition; moreover we establish a general criterion for propagation of chaos, based on the overlap. Our theorems lead to some new results when specialising to well-known models, such as the Sherrington-Kirkpatrick, the Hopfield and the random field Curie-Weiss model. 
\end{abstract}

\section{Introduction}\label{section:intro}
Let $J'\in \R^{N_1\times N_1}$ be a symmetric matrix with spectrum contained in some interval $[\l_{\min}, \l_{\max}]$ (if the matrix is random this statement must be understood with probability going to one as $N_1\to\infty$). Consider the Gibbs measure over $\{-1,1\}^{N_1}$
\be\label{eq:Gibbs}
\mathscr G_{\b,h}(\s):=\frac{1}{Z_{\b,h}}\exp\parav{\frac{\b}{2}\meanv{\s,J'\s}+\meanv{h,\s}}\,,
\ee
where $\b>0$, $h\in \R^{N_1}$ and $Z_{\b,h}$ is the partition function. Clearly, since $\s \in \{-1,1\}^{N_1}$,  a shift
$$
J'\to J'+\l \Id\,,\qquad \l\in\R
$$
does not alter the measure $\mathscr G_{\b,h}$. Our main aim in this work is to understand the measure $\mathscr G_{\b,h}$ from the angle of functional inequalities.

To explain our results, it will be instructive to impose the same normalization as in the work of Bauerschmidt and Bodineau \cite{baurschmidt2019simple}. In \cite{baurschmidt2019simple}, instead of considering arbitrary symmetric matrices, the authors considered
\be\label{eq:shift}
J:=J'-\l_{\min}\Id\,,
\ee
so that now the matrix $J$ is not only symmetric, but also positive semi-definite with spectrum contained in $[0,\l_{\max}-\l_{\min}]$. Therefore, there are vectors $\xi^{(1)},\ldots,\xi^{(N_2)}\in \R^{N_1}$, such that
\be\label{eq:decomposition}
J:=\frac{1}{N_1}\sum_{\mu=1}^{N_2}\xi^{(\mu)}(\xi^{(\mu)})^\top
\ee
(the normalization $(N_1)^{-1}$ is added for future convenience). In the sequel we will write $\a:=N_2/N_1$. 
Note that necessarily $N_2 \geq \mathrm{rank}(J)$, but the decomposition in \eqref{eq:decomposition} is in general not unique. 

Keeping \eqref{eq:decomposition} in mind, one can now rewrite $\mathscr G_{\b,h}$ as
\bea
\mathscr G_{\b,h}(\s)&=&\frac{1}{Z_{\b,h}}\exp\parav{\frac{\b}{2N_1} \sum_{\mu=1}^{N_2}\meanv{\s,\xi^{(\mu)}}^2+\meanv{h,\s}}\nn\\
&=&\frac{1}{Z_{\b,h}}\int_{\R^{N_2}} dz \exp\parav{-\frac{\sum_{\mu=1}^{N_2}z_\mu^2}{2}+\sqrt{\frac{\b}{ N_1}}\sum_{\mu=1}^{N_2}\sum_{i=1}^{N_1}\xi_i^{(\mu)}\s_iz_\mu+\sum_{i=1}^{N_1}h_i\s_i}\,,\nn\\\label{eq:HS}
\eea
where the second equality is the Hubbard-Stratonovich transformation \cite{stratonovich, kac, hubbard, siegert}. Such a representation suggests to introduce an auxiliary Gibbs measure, obtained by \eqref{eq:HS} by marginalising over the $\pm1$ spins at fixed $z\in \R^{N_2}$. We define
\be\label{eq:gaussianmodel}
G_{\b,h}(z) \ \propto\ \exp\parav{-\frac{\|z\|_2^2}{2}+\sum_{i=1}^{N_1}\log\cosh\parav{\sqrt{\frac {\b}{N_1}}\sum_{\mu=1}^{N_2}z_\mu\xi_i^{(\mu)}+h_i}}
\ee
and we will refer to it in this paper as the Gaussian model. The measure $G_{\b,h}$ has proven useful in a number of contexts, notably for the Hopfield model \cite{pastur}, that is also the primary motivation of this work. We will study the Gaussian model from the point of view of functional inequalities. Indeed, as an absolutely continuous measure with respect to the standard Gaussian density, $G_{\b,h}$ is particularly suitable to prove log-Sobolev or Poincar\'e type inequalities. 

Given the above perspective, we will then wish connect back to the discrete measure $\mathscr G_{\b,h}$ and prove functional inequalities in the discrete setting. This approach
however necessitates to establish transfer principles allowing to deduce these functional inequalities for the Ising spin Gibbs measure $\mathscr G_{\beta,h}$ from the ones proved for the Gaussian model \eqref{eq:gaussianmodel}. We achieve this in the present paper, and, in addition, we establish reverse transfer principles, bringing functional inequalities from $\mathscr G_{\b,h}$ to $G_{\b,h}$. We complement our analysis proving log-Sobolev type inequalities for the Gibbs measures $\mathscr G_{\b,h}$ either for small $\beta$ under the same spectral condition of \cite{baurschmidt2019simple} (namely, $\b(\l_{\max}-\l_{\min})<1$) and for large magnetic fields $h$, and proving increasing propagation of chaos for such models for marginals of $o(\sqrt N_1)$ spins in the case in which $N_2$ grows linearly with $N_1$.

\subsection{Functional inequalities} We now introduce the inequalities we shall consider in this work. Everywhere $\E_\mu$ denotes the expectation value w.r.t. the probability measure $\mu$. Recall that for every test function $g$
\be\label{eq:Ent.and.Var}
\Ent_\mu(g):=\E_\mu[g\log g]-\E_\mu[g]\log \E_\mu[g]\,,\qquad \Var_\mu(g):= \E_\mu[g^2]-\E_\mu[g]^2\,
\ee
(clearly to make the entropy well-defined we need that $\mu$ a.e. $g>0$). 

The definitions the functional inequalities we will focus on rely on the existence of a \emph{Dirichlet form} $\mathcal{E}$, a bi-linear form acting on functions. Below we outline the main functional inequalities appearing in our results, followed by the definition of the relevant Dirichlet forms. 

\begin{enumerate}
	\item {\bf Poincar\'e inequality:} We say a probability measure $\mu$ defined on a space $X$ satisfies a Poincar\'e inequality with constant $C>0$, if for every $g:X \to \R$,
	$$\mathrm{Var}_\mu(g) \leq C\mathcal{E}(g,g).$$
	\item {\bf Modified log-Sobolev inequality:} We say a probability measure $\mu$ defined on a space $X$ satisfies a modified log-Sobolev inequality with constant $C>0$, if for every $g:X \to \R_+$,
	$$\Ent_\mu(g) \leq C\mathcal{E}(g,\log(g)).$$
	\item {\bf Log-Sobolev inequality:} We say a probability measure $\mu$ defined on a space $X$ satisfies a log-Sobolev inequality with constant $C>0$, if for every $g:X \to \R_+$,
	$$\Ent_\mu(g) \leq C\mathcal{E}(\sqrt{g},\sqrt{g}).$$
\end{enumerate}
Given the above, we will consider the following Dirichlet forms, both in discrete and continuous settings.
\begin{enumerate}
\item {\bf The Dirichlet form associated to Glauber dynamics:}
In the discrete case, for a probability measure $\mathscr{G}$, on $\{-1,1\}^{N_1}$, define 
\be
\eta_i(\s):=\frac{\mathscr{G}(F_i\s)}{\mathscr{G}(\s)+\mathscr{G}(F_i\s)}\nn
\ee
where $F$ is the spin flip operator
\be
(F_i\s)_j:=\begin{cases}
-\s_i&j=i\\
\s_j&j\neq i
\end{cases}\,.\nn
\ee
With these notations, the discrete gradient reads
$$
(\nabla^d g)_i(\s)= (g\circ F_i)(\s)-g(\s)\,. 
$$

The Dirichlet form associated to its Glauber Dynamics is
\be\label{eq:Diri-Glauber}
\mathcal{E}^{\mathrm{GD}}_{\mathscr{G}}(f,g):= \E_{\Gi}\squarev{\sum_{i=1}^{N_1}(\nabla^d f)_i(\nabla^d g)_i\eta_i}\,.
\ee
For this form we will be interested in the Poincar\'e inequality and modified log-Sobolev inequalities. We will denote the best possible constants in these inequalities by $C^{disc}_{\mathrm{GD-P}}(\mathscr{G})$ and $C^{disc}_{\mathrm{GD-MLS}}(\mathscr{G})$ respectively.

\item {\bf Discrete gradient Dirichlet form: } We will also consider another Dirichlet form in the discrete case, based on the discrete gradient, as in \cite{baurschmidt2019simple}. Again, if  $\mathscr{G}$ is a probability measure on $\{-1,1\}^{N_1}$, define its gradient Dirichlet form by
\be\label{eq:Diri-Gradient}
\mathcal{E}^{\mathrm{Grad}}_{\mathscr{G}}(f,g):= \E_{\Gi}\squarev{\sum_{i=1}^{N_1}(\nabla^d f)_i(\nabla^d g)_i}\,,
\ee
For this form we will be interested in the Poincar\'e inequality and log-Sobolev inequalities. We will denote the best possible constants in these inequalities by $C^{disc}_{\mathrm{Grad-P}}(\mathscr{G})$ and $C^{disc}_{\mathrm{Grad-LS}}(\mathscr{G})$ respectively.

\item {\bf Continuous gradient Dirichlet form:} In the continuous setting, if $G$ is a probability measure on $\R^{N_2}$ we consider the standard gradient Dirichlet form
$$ \mathcal{E}_G(f,g) = \E_{G}\squarev{\sum_{i=1}^{N_2}(\nabla f)_i(\nabla g)_i}\,.$$
Here the chain rule shows us that the log-Sobolev inequality and its modified version are equivalent, so will only treat the Poincar\'e inequality and the log-Sobolev inequality. We will denote the best possible constants in these inequalities by $C^{cont}_{\mathrm{P}}(G)$ and $C^{cont}_{\mathrm{LS}}(G)$ respectively.
\end{enumerate}

All of the above functional inequalities play an important role, and are connected to both concentration of measure and to rapid mixing of associated Markov processes. For further background the reader is refereed to \cite{ledoux1999concentration}.

As for the models satisfying such functional inequalities we mention several relevant results. First, the paper \cite{baurschmidt2019simple} showed that whenever $\mathscr{G}$ is as in \eqref{eq:Gibbs}, then
$$C^{disc}_{\mathrm{Grad-LS}}(\mathscr{G}) \leq \frac{1}{1 - \beta(\lambda_{\max}(J)-\lambda_{\min}(J))},$$
provided that $\beta(\lambda_{\max}(J)-\lambda_{\min}(J)) < 1.$ Later in \cite{eldan2022spectral} the same bound was established for the Poincar\'e inequality $C^{disc}_{\mathrm{GD-P}}$, which was subsequently improved to a modified log-Sobolev inequality 
$$C^{disc}_{\mathrm{GD-MLS}}(\mathscr{G}) \leq \frac{1}{1 - \beta(\lambda_{\max}(J)-\lambda_{\min}(J))},$$
in \cite{chen2025localization, anari2022entropic}. As we will explain below, the constants $C^{disc}_{\mathrm{GD-MLS}}(\mathscr{G})$ and $C^{disc}_{\mathrm{Grad-LS}}(\mathscr{G})$ are not, in general, comparable, at least not in an obvious way, and so the method of the proofs of the above result turns out to be quite different. However, those proofs share one important component, which we alluded to in the introduction; they all rely on representing $\mathscr{G}$ as a mixture of simpler measures through some continuous measure. The end result then follows by establishing a transference principle from the continuous measure to $\mathscr{G}$. In this work we make this approach more systematic. We consider a natural decomposition of measures and establish transference principles which go in both ways. In particular, our approach allows to derive bounds on $C^{disc}_{\mathrm{GD-MLS}}(\mathscr{G})$ and $C^{disc}_{\mathrm{Grad-LS}}(\mathscr{G})$ from the same fundamental principles, and can even allow to compare between the two. More so, as we will demonstrate, this point of view then allows to derive, for specific models of interest, new functional inequalities. 
\subsection{Main results}

We first state our transference principles between the various log-Sobolev inequalities. Below and throughout the paper, whenever the positive-definite interaction matrix $J$ is clear from the context, we will write $\lambda_{\mathrm{max}} := \lambda_{\mathrm{max}}(J)$, for its maximal eigenvalue.
\begin{theorem} \label{thm:transfer}
	Let $J$ be an $N_1\times N_1$ positive definite matrix, with $\|J\|_{\mathrm{op}} = \l_{\max}$, and let $\mathscr G_{\beta,h}$ and $G_{\beta,h}$ be as in \eqref{eq:Gibbs} and \eqref{eq:gaussianmodel}. Then, for any $h \in \R^{N_1}$ the following holds:
	\begin{enumerate}
		\item {\bf Continuous gradient LSI implies discrete Glauber MLSI:} $$C^{disc}_{\mathrm{GD-MLS}}(\mathscr{G}_{\beta,h})\leq 1+\frac{1}{2}C^{cont}_{\ls}(G_{\b,h})\beta\lambda_{\mathrm{max}};$$
		\item {\bf Continuous gradient LSI implies discrete Gradient LSI:} 
		$$C^{disc}_{\mathrm{Grad-LS}}(\mathscr{G}_{\beta,h})\leq 1+\frac{1}{2}C^{cont}_{\ls}(G_{\b,h})\beta\lambda_{\mathrm{max}};$$
		\item {\bf Discrete Glauber MLSI implies continuous gradient LSI:} 
		$$C^{cont}_{\ls}(G_{\b,h})\leq 2 + 16C^{disc}_{\mathrm{GD-MLS}}(\mathscr{G}_{\beta,h})\beta\lambda_{\max}e^{\beta\lambda_{\max}}.$$
	\end{enumerate}
\end{theorem}
We note that the literature contain other transference principles, which are similar to $(1)$ and $(2)$ in Theorem \ref{thm:transfer}, see for example \cite{BB} and \cite{bauerschmidt2024stochastic}. However, to the best of our knowledge, item $(3)$ from Theorem \ref{thm:transfer} seems to be new. Not only that, from $(2)$ and $(3)$ above, we immediately obtain the following comparison between the constants of the gradient and Glauber log-Sobolev inequalities.
\begin{corollary} \label{cor:LSequivs}
	Under the same conditions of Theorem \ref{thm:transfer}, let $$f(x) :=  1 + 2\beta\lambda_{\max}\left(\frac{1}{2}+4x\beta\lambda_{\max}e^{\beta\lambda_{\max}}\right).$$
	Then,
	$$C^{disc}_{\mathrm{Grad-LS}}(\mathscr{G}_{\beta,h}) \leq f\left(C^{disc}_{\mathrm{GD-MLS}}(\mathscr{G}_{\beta,h})\right).$$
\end{corollary}
The main upshot of Corollary \ref{cor:LSequivs} is that a dimension-free bound on $C^{disc}_{\mathrm{GD-MLS}}$ immediately implies a corresponding bound $C^{disc}_{\mathrm{Grad-LS}}$, provided $\beta\lambda_{\max}$ is bounded. If one would consider spectral gaps instead, then a similar comparison, with no dependence on $\beta$ and $J$ holds trivially. Indeed, as was observed in \cite{eldan2022spectral}, by definition $\mathcal{E}^{\mathrm{GD}}(f) \leq \mathcal{E}^{\mathrm{Grad}}(f)$. However, we are not aware of similar results which allow to compare a modified log-Sobolev inequality, coming from Glauber dynamics, to the log-Sobolev inequality of the gradient.

Interestingly, the proof of $(3)$ and $(1)$ from Theorem \ref{thm:transfer} also implies that when $\mathscr{G}_{\beta,h}$ satisfies a modified log-Sobolev inequality, in addition to the gradient log-Sobolev inequality it also satisfies \emph{approximate tensorization of entropy}, as in \cite{caputo2025factorizations}. Previously, such results were only known under additional assumptions of bounded densities \cite{anari2021entropic}. 

Let us mention that Theorem \ref{thm:transfer} is missing one potential direction. Namely, whether the discrete gradient LSI implies the continuous gradient LSI constant. We were unable to prove or refute this direction, which would upgrade the one-sided implication of Corollary \ref{cor:LSequivs} to an equiv lance. However, we could prove the analogous statement at the level of Poincar\'e inequalities.

\begin{theorem} \label{thm:poincaretransfer}
	Let $J$ be an $N_1\times N_1$ positive definite matrix. Then, in the same setting of Theorem \ref{thm:transfer}, the following holds:
	\begin{enumerate}
		\item {\bf Continuous gradient PI implies discrete Glauber PI:} $$C^{disc}_{\mathrm{GD-P}}(\mathscr{G}_{\beta,h})\leq 1+C^{cont}_{\mathrm{P}}(G_{\b,h})\beta\lambda_{\mathrm{max}};$$
		\item {\bf Discrete gradient PI implies continuous gradient PI:} 
		$$C^{cont}_{\mathrm{P}}(G_{\b,h})\leq 1 + C_{\mathrm{Grad-P}}^{disc}(\mathscr{G}_{\beta,h})\left(e^{4\beta\lambda_{\max}}-1\right).$$
	\end{enumerate}
\end{theorem}
Remark that the other implications from Theorem \ref{thm:transfer} also hold for the Poincar\'e inequalities, namely
\begin{enumerate}
	\item[(3)] {\bf Continuous gradient PI implies discrete Gradient PI:} $$C^{disc}_{\mathrm{Grad-P}}(\mathscr{G}_{\beta,h})\leq 1+C^{cont}_{\mathrm{P}}(G_{\b,h})\beta\lambda_{\mathrm{max}};$$
	\item[(4)] {\bf Discrete Glauber PI implies continuous gradient PI:} 
	$$C^{cont}_{\mathrm{P}}(G_{\b,h})\leq 1 + 2C_{\mathrm{GD-P}}^{disc}(\mathscr{G}_{\beta,h})\beta\lambda_{\max}e^{\beta\lambda_{\max}}.$$
\end{enumerate}
However, the proofs are virtually identical to the analogue statements in Theorem \ref{thm:transfer}, with some simplified parts; so we leave all the details to the interested reader. We focus on the two cases in Theorem \ref{thm:poincaretransfer} since together they imply the following corollary.
\begin{corollary} \label{cor:PIequivs}
	Under the same conditions of Theorem \ref{thm:poincaretransfer}, let $$f(x) =  1 + \beta\lambda_{\max}\left(1+x\left(e^{4\beta\lambda_{\max}}-1\right)\right).$$
	Then,
	$$
	C^{disc}_{\mathrm{GD-PI}}(\mathscr{G}_{\beta,h}) \leq f\left(C^{disc}_{\mathrm{Grad-PI}}(\mathscr{G}_{\beta,h})\right).$$
	Therefore, $C^{disc}_{\mathrm{GD-PI}}(\mathscr{G}_{\beta,h})$ is finite if and only if $C^{disc}_{\mathrm{Grad-PI}}(\mathscr{G}_{\beta,h})$ is so. 
\end{corollary}
As we have already mentioned before, the fact that boundedness of $C^{disc}_{\mathrm{GD-PI}}(\mathscr{G}_{\beta,h})$ implies that also $C^{disc}_{\mathrm{Grad-PI}}(\mathscr{G}_{\beta,h})$ is finite holds trivially, since $$\mathcal{E}^{\mathrm{GD}}_{\mathscr{G}} \leq \mathcal{E}^{\mathrm{Grad}}_{\mathscr{G}} .$$
In contrast, the implication in Corollary \ref{cor:PIequivs} is somewhat surprising, since as observed in \cite{eldan2022spectral} we sometimes have
$$ e^{\Omega(\sqrt{N_1})}\cdot\mathcal{E}^{\mathrm{GD}}_{\mathscr{G}}(f)\leq \mathcal{E}^{\mathrm{Grad}}_{\mathscr{G}}(f),$$
for appropriately chosen measure $\mathscr G$ and particular function $f$, which necessarily has small variance. For example, in \cite{eldan2022spectral}, the authors show it for the Sherrington-Kirkpatrick measure and $f$ which is supported on single site.
Thus, a priori, one would not expect these two Poincar\'e inequalities to be equivalent, up to the model-dependent quantity $\beta\lambda_{\max}$, as implied by Corollary \ref{cor:PIequivs}. It is an interesting open question whether the same equivalence also holds for log-Sobolev inequalities.

Finally we show that for some choice of parameters $(\b,h)$, the models under consideration satisfy a log-Sobolev inequality. In the theorem below, we establish a log Sobolev inequality in two different settings. First, we use the spectral width of the matrix $J'$. Thus we derive a high temperature condition that coincides with the one from \cite{anari2022entropic, baurschmidt2019simple,  chen2025localization}; also, our proof is similarly very simple (it uses log-concavity), and we recover different functional inequalities using a single unified framework. The second result has a different flavour. It involves specific large external fields, whose addition can guarantee a (modified) log-Sobolev inequality, to arbitrary models. Such a large field condition is very general, but probably sub-optimal for most models.

\begin{theorem}\label{theorem:LSI}
	Let $J$ be an $N_1\times N_1$ positive definite matrix, and let $\mathscr G_{\beta,h}$ and $G_{\beta,h}$ be as in \eqref{eq:Gibbs} and \eqref{eq:gaussianmodel}. The following hold:
	\begin{itemize}
		\item[i)] 
Assume $\b\l_{\max}<1$ and that $h\in \R^{N_1}$ is arbitrary. We have
\bea
C_{\rm{GD-MLS}}(\Gi_{\b,h})&\leq& 1+\frac{4\b\l_{\max}}{1-\b\l_{\max}}\nonumber\\
C_{\rm{Grad-LS}}(\Gi_{\b,h})&\leq& 1+\frac{4\b\l_{\max}}{1-\b\l_{\max}}\,.\nonumber
\eea
\item[ii)] Assume that $\b\geq0$ and that $h \in \R^{N_1}$ satisfies
\be\label{eq:largeHAss}
\min_{i}|h_i|+\b\sign(h_i)\sum_{j=1}^{N_1}J_{ij}\sign (h_j)\geq 5\b \l_{\max}+\frac12\log(2N_1)\,.
\ee
Then,
\bea
C_{\rm{GD-MLS}}(\Gi_{\b,h})&\leq& 1+30\b\l_{\max}\,,\label{eq:largeh1}\\
C_{\rm{Grad-LS}}(\Gi_{\b,h})&\leq& 1+30\b\l_{\max}\,. \label{eq:largeh2}
\eea
	\end{itemize}
\end{theorem}
\begin{remark}
The assumption \eqref{eq:largeHAss} takes a simpler form if $h_i=\bar h$ for all $i\in[N_1]$. In this case, since $\min_{i}\left|\sum_{j=1}^{N_1}J_{ij}\right|\leq \sqrt{\frac{\sum_{i=1}^{N_1}(\sum_{j=1}^{N_1}J_{ij})^2}{N_1}}\leq\l_{\max}$, 
it reads as
\be\label{eq:largeHAss2}
|\bar h|\geq 11\cdot\b \l_{\max}+\frac12\log(2N_1)\,. 
\ee
This clarifies the minimal assumptions on the vector $h\in\R^{N_1}$ such that \eqref{eq:largeh1}, \eqref{eq:largeh2} hold in general: each component must be of order $\log N_1$, therefore the Euclidean norm scales as $\sqrt{N_1}\log N_1$. It is instructive to compare this result to some recent works exploiting an apriori spectral analysis of certain \emph{sub-matrices} of $J$. Specifically, in \cite{bandeira2026mixing} the authors establish a Poincar\'e inequality by adding an external field of the form  $h = \bar{h}{\bf 1}$, for some $\bar{h} = \Theta(1)$ and in \cite{paliy2026rapid} a modified log-Sobolev inequality was derived. This approach turn out to be quite useful and applies to many models of interest, such as the Sherrington-Kirkpatrick model \emph{at any temperature}. On the other hand, our bound \eqref{eq:largeh1} is more general, since we require no assumption on the matrix $J$. That is also the reason we obtain a weaker guarantee on the admissible field.

In light of the foregoing discussion, we expect our result to be suboptimal. As we will show below in the forthcoming Proposition \ref{prop:CW}, for specific cases our method implies a stronger conclusion. We can both show that, in some cases, one can take much smaller fields, and that \emph{most fields} will entail a modified log-Sobolev inequality, rather than one specific choice. 
\end{remark}

Next, we show that a Poincar\'e inequality implies increasing propagation of chaos for the models under consideration. Let us first recall what increasing propagation of chaos is. Consider the measure $\mathscr{G}_{\b,0}$ on $\{-1,1\}^{N_1}$. Note that, since $h=0$, by symmetry we automatically get that if $\s \sim \mathscr{G}_{\b,0}$, then \begin{equation} \label{eq:symmetry}
-\s \overset{\mathrm{law}}{=}\s.
\end{equation}
We denote by $\zeta$ the unbiased uniform probability over $\{-1,1\}$, and for $k\in[N_1]$ we write $\zeta^{\otimes k}$ to be the product law on $\{-1,1\}^k$. We also denote by $\mathscr{G}^k$ a $k$ dimensional marginal of $\mathscr{G}_{\beta,0}$. We will assume that the coordinates are indistinguishable \emph{on average}, that is, for all $k\in[N_1]$, all the $k$ dimensional marginals of $\mathscr{G}_{\beta,0}$ are the same \emph{on average}. In particular, our results requires the interaction matrix to be random and its law to be invariant to permuting the columns and rows. This is, for example, satisfied by both the Hopfield and the Sherrington-Kirkpatrick models.

\begin{definition}[Permutation Invariant Random Matrices] \label{def:permu}
	Let $J$ be a random $N_1\times N_1$ symmetric matrix. We say that the law of $J$ is permutation invariant if the law of the random quadratic form $x \to \langle x,Jx\rangle$ is invariant to permuting the coordinates of the input $x$.
	Equivalently if $\sigma$ is any permutation on $N_1$ elements and $P_\sigma$ is its associated permutation matrix, then
	$$P^\top_\sigma J P_\sigma \stackrel{\mathrm{law}}{=} J.$$
\end{definition}

For a sequence $k:=k_{N_1}\leq N_1$ we say that the $k$-marginals of $\mathscr{G}$ exhibit propagation of chaos iff
\be \mathrm{TV}\left(\mathscr{G}^k,\zeta^{\otimes k}\right)\xrightarrow{N_1\to \infty} 0,
\ee
where $\mathrm{TV}$ stands for total variation distance. As a matter of fact, we will rather work with the stronger distance between probabilities, that is the chi-squared distance:
\be
\chi^2(\mu||\nu):=\E_{\mu}\squarev{\frac{\mu}{\nu}}-1\,. \nonumber 
\ee
Indeed, it is well-known, that
\be\label{eq:pisnker}
\mathrm{TV}\left(\mu,\nu\right)\leq\frac12\sqrt{\chi^2(\mu||\nu)}\,. 
\ee

We can now state our result which applies to random interaction matrices with permutation invariant laws. 

\begin{theorem}\label{thm:propagation}
	Assume that $J$ is a random matrix with permutation invariant law, as in Definition \ref{def:permu}, and let $\mathscr G_{\beta,0}$ be as in \eqref{eq:Gibbs}. Assume further that there is a high probability event $\Omega$, such that, for almost all realisations of the matrix $J$ on $\Omega$,
	$$C^{disc}_{\mathrm{GD-P}}(\mathscr G_{\beta,0})<\infty.
	$$ 
	Then, for any sequence $k = o(\sqrt{N_1})$,
	$$ \E_J\left[\mathrm{TV}\left(\mathscr G_{\beta,0}^k,\zeta^{\otimes k}\right)\right]\xrightarrow{N_1\to \infty} 0,$$
	where the expectation is with respect to the randomness of the matrix $J$.
\end{theorem}
In other words, the $o(\sqrt N_1)$-marginals of $\mathscr G_{\beta,0}$ exhibit propagation of chaos.

	We phrased Theorem \ref{thm:propagation} with respect to the Poincar\'e inequality associated to Glauber dynamics. However, thanks to Theorem \ref{thm:poincaretransfer} the same result also holds for the discrete gradient Poincar\'e inequality, provided the interaction matrices remain bounded.

We also explain why, in many cases of interest, the regime in Theorem \ref{thm:propagation} is essentially sharp, at least for the $\chi^2$ distance. For that, a central role is played by the overlap 
\be
R(\s,\bar{\s}):=\frac{1}{N_1}\sum_{i=1}^{N_1}\s_i\bar{\s}_i\,,
\ee
which is a determining factor in the proof of Theorem \ref{thm:propagation}. Indeed, there we used the Poincar\'e inequality to essentially impose that $R$ is of order $\frac{1}{\sqrt{N}}$, which implies propagation of chaos up to $k = o(\sqrt{N})$. Below, we show that, to go beyond this regime, one needs finer information, and what matters is $\E[R^2]$.
	\begin{proposition}\label{prop:chaos}
		In the same setting of Theorem \ref{thm:propagation}, suppose that
		$$\liminf_{N_1\to\infty} N_1\E_J\left[\E_{\mathscr{G}_{\b,0}\otimes \mathscr{G}_{\b,0}}[R^2]\right] > 1.$$ Then, if $k \geq c\sqrt{N_1}$ for some constant $c > 0$, then
		$$\liminf\limits_{N_1\to\infty}\E_J[\chi^2\left(\mathscr{G}_{\b,0}^k||\zeta^{\otimes k}\right)] > 0.$$
	\end{proposition}

For many models of interest, it is proved or predicted that the variance overlap in the high temperature regime is of order $c/N_1$, where the constant $c$, typically depending on $\b$, is strictly larger than 1. This information, in combination with our last proposition, would give us a negative result for what concern propagation of chaos in the $\chi^2$ distance (which does not exclude increasing propagation of chaos, due to \eqref{eq:pisnker}). We will discuss that further analysing the SK model in the next section.


\subsection{Models of interest}
Next, we discuss the implications of the aforementioned results on some model of interest in statistical mechanics. 
Our assumptions encompass among the other the Sherrington-Kirkpatrick (SK) model \cite{sherrington_kirkpatrick75}, the Hopfield model \cite{hop}, ferromagnetic models on d-regular graphs, to mention a few. 

We first discuss the Sherrington-Kirkpatrick model, whose Gibbs measure writes as
\be
\Gi^{\mathrm{SK}}_{\b,h}(\s)=\frac{1}{Z_{\b,h}}\exp\parav{\b\sum_{i<j}J'_{ij}\s_i\s_j+h\sum_{i=1}^{N_1}\s_i}\,, 
\ee
where $J'$ is a Wigner matrix. It is well known that the spectrum of $J'$ is asymptotically localised in $[-2, 2]$, and so the shift $J=J'+ 2 \mathbb I$ makes $J$ positive semidefinite. We can then choose the $N_1$-dimensional vectors $\xi^{(1)}\ldots \xi^{(N_1)}$ as the columns of $\sqrt{J}$. These are not independent, but this does not matter much: what is important is that $\l_{\max}(J)=4$ corresponds to the spectral width of $J'$. Under this condition, our Theorem \ref{theorem:LSI} recovers the results of \cite{eldan2022spectral,el2025sampling,baurschmidt2019simple, anari2022entropic}.  

Our result on increasing propagation of chaos has the following implication for the SK model. Take $h=0$ and  $\beta < 1$. In this case, by \cite[Proposition 3.2]{bardina2004higher},
	$$\E_J\left[\E_{\Gi^{SK}_{\b,0}\otimes \Gi^{SK}_{\b,0}}[R^2]\right] \geq \frac{1}{N_1(1-\beta^2)} + O\left(\frac{1}{N_1^2}\right).$$
	Furthermore, in the same regime, it is now known that, with high probability, $\Gi^{SK}_{\b,h}(\s)$ satisfies a Poincar\'e inequality with a dimension-free constant \cite{openai2026spectralgap}. 	We then immediately get the following corollary of Theorem \ref{thm:propagation} and Proposition \ref{prop:chaos}. 
	\begin{corollary}\label{cor:SKchaos}
		Suppose that $\mathscr{G}$ corresponds to the Sherrington-Kirkptrick model $h=0$ and any $\b<1$.
		Then, for all $k=o(\sqrt {N_1})$ 
		$$
		\E_J\left[\mathrm{TV}\left(\mathscr{G}^k,\zeta^{\otimes k}\right)\right]\xrightarrow{N_1\to \infty} 0\,. $$
		If $k \geq c\sqrt{N_1}$,	$$\liminf\limits_{N_1\to \infty} 	\E_J\left[\chi^2\left(\mathscr{G}^k||\zeta^{\otimes k}\right)\right]  > 0.$$
	\end{corollary}
The first implication is strictly contained in an old result of Talagrand, proving the same for the total variation distance and all $\b<1$ (see \cite[Theorem 1.8]{Talagrand1998SK}). The second implication is a strong indication towards optimality of the threshold $k=o(\sqrt {N_1})$. 

\

Our results are more compelling when we look at the Hopfield model, where, compared to the SK model, much less is known. The Gibbs measure for $\b>0$ and $h\in\R^{N_1}$ is
\be\label{eq:GiHop}
\Gi^{H}_{\b,h}(\s)=\frac{1}{Z_{\b,h}}\exp\parav{\frac\b{2N_1}\sum_{\mu=1}^{N_2}\meanv{\xi^{(\mu)},\s}^2+\meanv{h,\s}}\,. 
\ee
The vectors $\xi^{(1)},\ldots,\xi^{(N_2)}$ are independent with i.i.d. symmetric components of unitary variance and finite $p$-th moment for $p>4$ (in the original formulation of the model and in most of the successive developments they took only $\pm1$ values). The representation via the Hubbard-Stratonovic transformation was introduced for the Hopfield model by Pastur and Figotin long ago \cite{pastur}, and since then used in many contributions \cite{bov-gen}\cite{talahop}\cite{lowe2026hightemperature}. Note that the matrix $J$ is simply the sample covariance matrix of i.i.d. patterns, therefore it follows asymptotically a Marchenko-Pastur distribution and its spectrum localises in the interval $[\l_-, \l_+]$ (plus an atom at zero if $\a<1$), where
\be
\l_{\pm}:=(1\pm \sqrt\a)^2\,,
\ee
and where we recall that $\a:=N_2/N_1$ (see for instance \cite[Theorem 3.6 and 5.11]{BaiSilverstein2010}). The matrix $J$ is already positive and the shift with the smallest eigenvalue (\ref{eq:shift}) is therefore not necessary, albeit it is useful to obtain the maximal range of validity of the log-Sobolev inequality via Theorem \ref{theorem:LSI}, as in \cite{baurschmidt2019simple}. For the Hopfield model the shift works as follows: if $\a \leq 1$, then the matrix $J'$ has a zero eigenvalue, so there is no shift; if $\a > 1$, then $J'$ has a positive minimal eigenvalue and $\l_{\max}-\l_{\min}=4\sqrt\a$. Therefore, we define the critical line (for $h=0$)
\be\label{eq:spectralwidth}
\a_c(\b):=\begin{cases}
\frac 1{(4\b)^2}&\b\in\squarev{0,\frac14}\\
\parav{1-\frac 1{\sqrt\b}}^2&\b\in\squarev{\frac14,1}
\end{cases}\,
\ee
and the spectral condition, as in Theorem \ref{theorem:LSI}, implies a modified log-Sobolev inequality for $\a<\a_c(\b)$. 
Similarly as in the SK model, this does not coincide with the known high temperature condition, where for instance Talagrand \cite{talahop} proved that the quenched free energy equals its annealed expression, that is
\be\label{eqLHT}
\b(1+\sqrt\a)<1\,. 
\ee
We stress that, despite the fact we call the condition \eqref{eq:spectralwidth} \textit{critical}, we do not believe it carries a special meaning for the model and can probably be improved by finer estimates, see \cite{Trickle-Down} for an example.

\begin{figure}[ht]\label{fig:crit-hop}
\includegraphics[width=8cm]{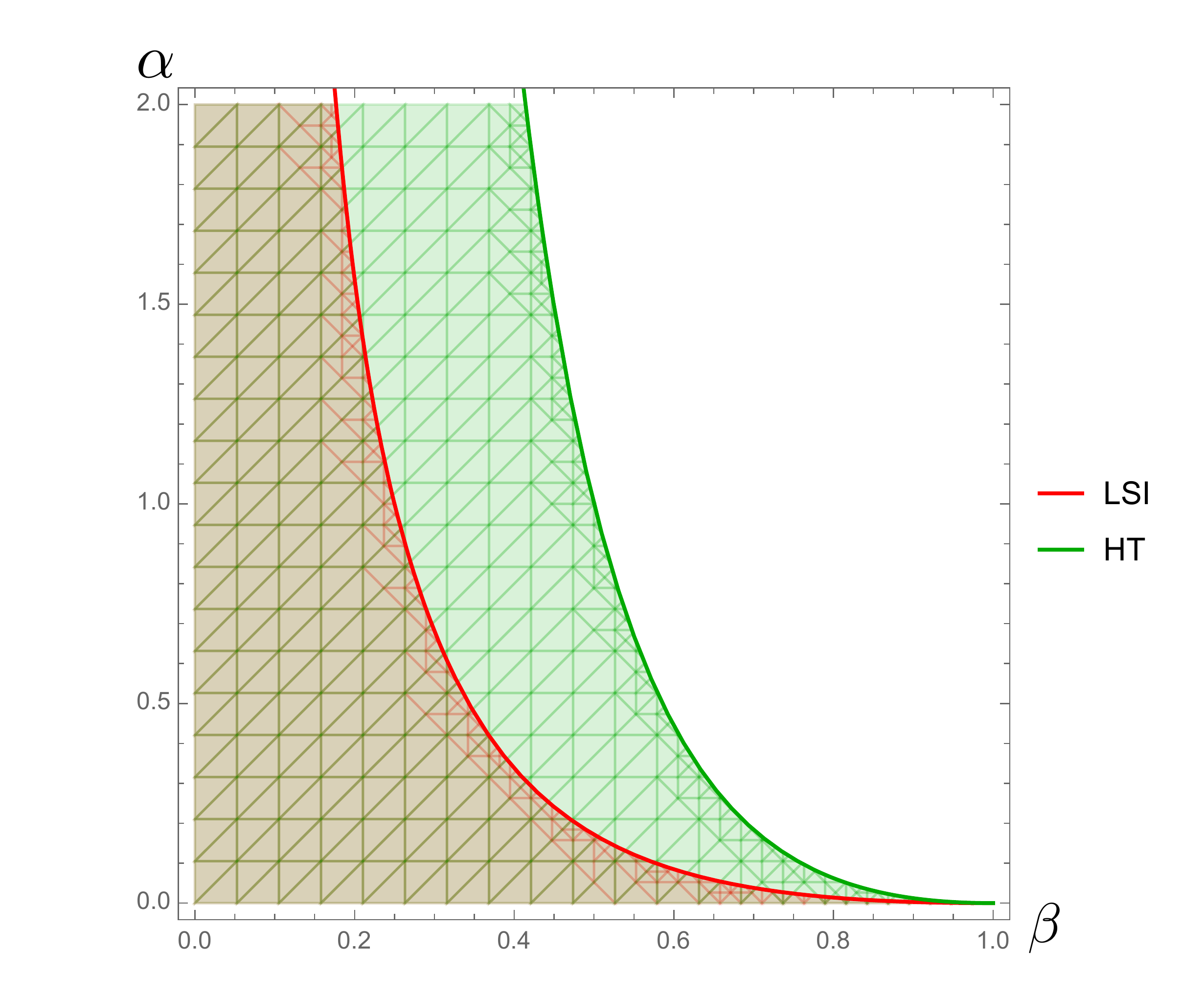}
\caption{Critical lines in the Hopfield model. The red line is the threshold for the log-Sobolev inequality (LSI) of Theorem \ref{theorem:LSI}, namely $\a< \a_c$, defined in \eqref{eq:spectralwidth}; the green one is the high temperature (HT) condition \eqref{eqLHT}. }
\end{figure}

\

So far, our consideration where limited to $h=0$. Improving on our general result for very large external fields of Theorem \ref{theorem:LSI}, for the Hopfield model we can prove log-Sobolev inequalities also in presence of a symmetric random external field with a given variance. The technique we develop permits us to investigate only the regime $\a\to0$, in which the Hopfield model shows a ferromagnetic behaviour. Indeed, as a warm-up, we first prove log-Sobolev inequalities for a simpler yet interesting model, namely the random field Curie Weiss model, see for instance \cite[Chapter 14,15]{Bovier2015}\cite{Kabluchko_2024}\cite{li2026overlap}.
We define $\Gi^{\mathrm{CW}}_{\beta,h}$, the Curie-Weiss measure in Section \ref{sec:CWproof}. For now, it will suffice to say that it corresponds to the Ising measure with $J = \frac{1}{n}\mathbf 1 \mathbf 1^T$, as its interaction matrix.
\begin{proposition}\label{prop:CW} 
	Let $h\in\R^{N_1}$ be a random vector with i.i.d. symmetric components with finite variance and bounded density. If $L$ is a bound on the density on $h_1$, assume that for some $\e>0$
	\be
	\chi_\e(\b,h):=1 - 2\b L-\e>0\,. \nn
	\ee
	Then, with probability at least $1-2e^{-\frac{\e^2N_1}{2\b^2}}$,
	\bea
C_{\rm{GD-MLS}}(\Gi^{\mathrm{CW}}_{\beta,h})&\leq& 1+\frac{4\b}{\chi_\e(\b,h)}\,,\nn\\
C_{\rm{Grad-LS}}(\Gi^{\mathrm{CW}}_{\beta,h})&\leq& 1+\frac{4\b}{\chi_\e(\b,h)}\,. \nn
\eea
\end{proposition}

A similar result holds for the Hopfield model and it is relevant for $\a\to0$ (in which case $\l_{\max}\to1$). Specifically, we will require $N_2 = o(N_1^\frac{1}{3})$.

\begin{proposition}\label{prop:Hop}
	 Let $N_1, N_2\in\N$ with $N_2=o(N_1^\frac{1}{3})$. Assume that $\xi^{(1)}\ldots\xi^{(N_2)}\in \R^{N_1}$ are independent patterns with  i.i.d. symmetric components with unit variance, such that
	 $$
	 P\parav{\|\xi^{(1)}\|_2\lesssim \sqrt{N_2}}\geq 1-e^{-cN_2}\,.
	 $$
	  Let $h\in \R^{N_1}$ be an independent random vector with independent symmetric components, such that one of the two subsequent assumptions holds
\begin{itemize}
	\item[i)] $h_1$ is supported on $[-M,M]$, $M$ being the unique positive inflection point of the function $\tanh^2$.
	\item [ii)] $h_1$ has a symmetric density strictly decreasing on $[0,
	\infty)$.
	\end{itemize}	  
	  Consider the Gibbs measure of the Hopfield model
	 \be
\Gi^{\mathrm{H}}_{\b,h}(\s)=\frac{1}{Z_{\b,h}}\exp\parav{\frac\b{2N_1}\sum_{\mu=1}^{N_2}\meanv{\xi^{(\mu)},\s}^2+\meanv{h,\s}}\,\nn. 
\ee
	Take $\e>0$ and assume that
	\be
	\chi_{\e}(\b,h):=1-\b\l_{\max}\parav{1-\E_{h_1}[\tanh^2\parav{ h_1}]}-\e>0\,. \label{eq:finitepatternsass}
	\ee
	Then, with high probability it holds that
	\bea
C_{\rm{GD-MLS}}(\Gi^{\mathrm{H}}_{\beta,h})&\leq& 1+\frac{4\b\l_{\max}}{\chi_\e(\b,h)}\,,\nn\\
C_{\rm{Grad-LS}}(\Gi^{\mathrm{H}}_{\beta,h})&\leq& 1+\frac{4\b\l_{\max}}{\chi_\e(\b,h)}\,. \nn
\eea
	\end{proposition}
Compared to Proposition \ref{prop:Hop}, Proposition \ref{prop:CW} is much more flexible with respect to the allowed laws of $h_1$. We do not think that the restriction in Proposition \ref{prop:Hop} is essential and we view it as an artifact of the proof. We also point out that since $|\tanh^2(x)| \xrightarrow{|x| \to 1} 1$, we can always ensure that condition \eqref{eq:finitepatternsass} holds, by re-scaling $h$ to have a large enough variance. Propositions \ref{prop:CW} and Propositions \ref{prop:Hop} to similar results about random field models such as \cite{alaoui2023fast} for Ising measures on lattices and \cite{han2026glauber} for Ising models on bounded degree graphs.

\begin{figure}[ht]\label{fig:crit-hop}
\includegraphics[width=14cm]{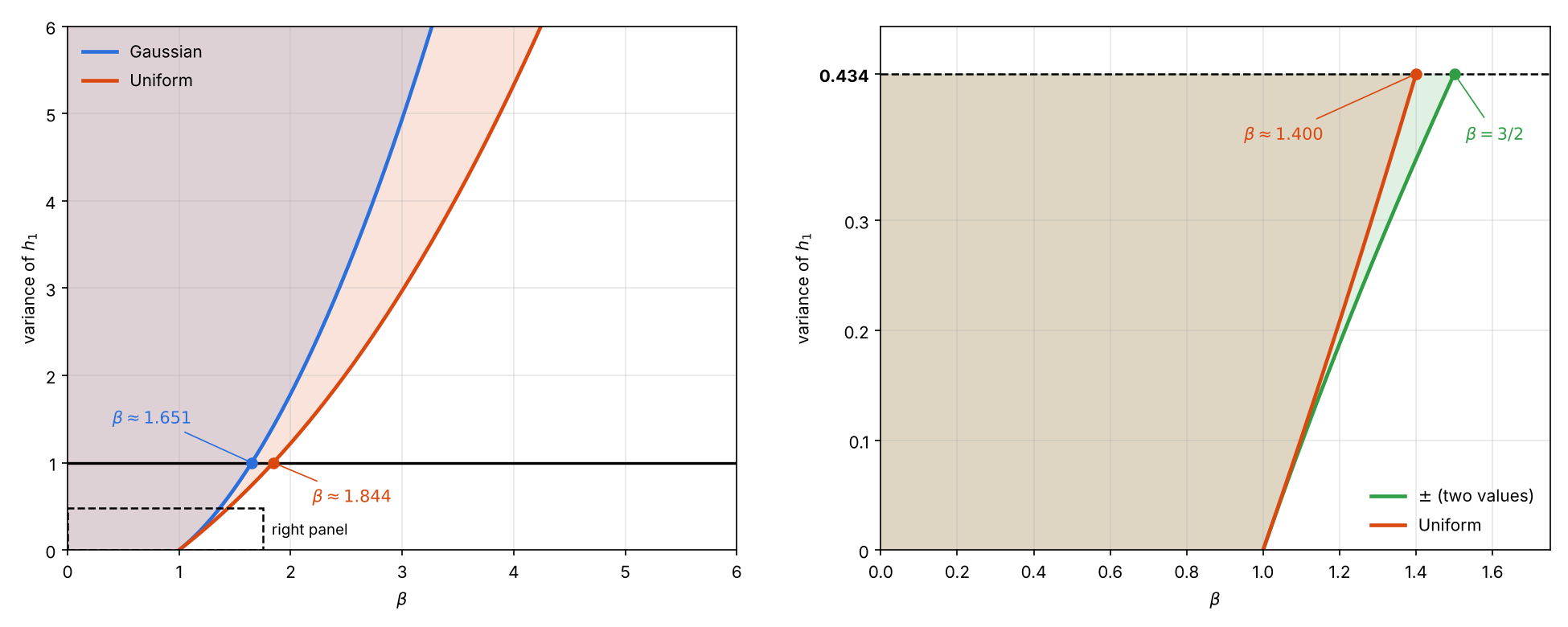}
\caption{The condition \eqref{eq:finitepatternsass} for different distributions of $h_1$. Left panel: $h_1$ uniform (in red) vs $h_1$ a centred Gaussian (in blue). Uniformly distributed external fields give a larger high-temperature region for every variance. Right panel: $h_1$ uniform (in red) vs $h_1$ binary symmetric variable (in green), for bounded variances. For those values of the variance for which we achieved control, the binary external fields give a larger high-temperature region.}
\end{figure}

\ 
 
We discuss finally the implications of Theorem \ref{thm:propagation} for the Hopfield model. IN what follows we set $\mathscr G:=\mathscr G^H_{\b,0}$ and $G:=G^H_{\b,0}$. The recent work by L\"owe \cite{lowe2026hightemperature} proves increasing propagation of chaos for $k$-marginals, under the condition $kN_2/N_1\to0$ as $N_1\to\infty$. The approach is very similar to ours, as it builds on the Hubbard-Stratonovic transformation. L\"owe starts by the general inequality (see \cite[Lemma 2.3]{lowe2026hightemperature})
\be\label{eq:lowe}
\mathrm{TV}\left(\mathscr{G}^k,\zeta^{\otimes k}\right)\leq \E_{G}\squarev{\sqrt{\frac{\b}{N_1}\sum_{i=1}^{k}{\meanv{{z,\xi^{(i)}}}}^2}}
\ee
From that, one can bound
\be
\mathrm{TV}\left(\mathscr{G}^k,\zeta^{\otimes k}\right)\leq \sqrt{\frac{\b k}{N_1}}\E_{G}[\|z\|_2]\sup_{\|\theta\|_2=1}\sqrt{\frac{1}{k}\sum_{i=1}^{k}\meanv{{\theta,\xi^{(i)}}}^2}\nn\,, 
\ee
for every realisation of the patterns. Now, one observes two things: the first is that, at high temperature, $G$ is log-concave, thus $\E_{G}[\|z\|_2]\leq \sqrt {N_2}$; secondly, under fairly general assumptions on the pattern distribution (see or instance \cite[Theorem 14.3.1]{talagrand2021upper}), if $k\geq N_2$ 
$$
\sup_{\|\theta\|_2=1}\sqrt{\frac{1}{k}\sum_{i=1}^{k}\meanv{{\theta,\xi^{(i)}}}^2}\leq 1+c\parav{\frac{k}{N_1}}^{\frac14}\,
$$
with probability exponentially close to one.
Thus,
\be
\mathrm{TV}\left(\mathscr{G}^k,\zeta^{\otimes k}\right)\lesssim \sqrt{\a k \b}\,.
\ee
This bound requires $k\a\to0$ and seems hard to improve without new ideas. Our approach through Theorem \ref{thm:propagation} is completely different, but it allows us to achieve increasing propagation of chaos for $k=o(\sqrt{N_1})$ for finite $\a$. Similar to the SK model, from the equation in \eqref{eq:spectralwidth}, we know that if $\alpha < \alpha_c(\beta)$, then, with high probability, $\Gi^{\mathrm{H}}_{\beta,h}$ satisfies a Poincar\'e inequality with a dimension free constant. 
Hence, again, Theorem \ref{thm:propagation} and Proposition \ref{prop:chaos} immediately yield the following result. 
\begin{corollary}\label{cor:Hopchaos}
Suppose that $\mathscr{G} = \Gi^{\mathrm{H}}_{\beta,h}$ corresponds to the Hopfield model with no external field. Suppose further that $\alpha \leq \alpha_c(\beta)$, with $\alpha_c(\beta)$ as in \eqref{eq:spectralwidth}.
		Then, for all $k=o(\sqrt {N_1})$ 
		$$
		\E_J\left[\mathrm{TV}\left(\mathscr{G}^k,\zeta^{\otimes k}\right)\right]\xrightarrow{N_1\to \infty} 0\,. $$
\end{corollary}

It is not clear to us whether or not the condition $k=o(\sqrt{N_1})$ is the right threshold for increasing propagation of chaos in the Hopfield model. Indeed, it is well-known that for the Curie-Weiss model $k=o(N_1)$ is the optimal threshold for $\b<1$ \cite{BenArous1999}\cite{Jalowy_Kabluchko_Lowe_Marynych_2023}. Thus, even taking for true that $k=o(\sqrt{N_1})$ is optimal for the SK model (see the discussion above), since the Hopfield model exhibits both ferromagnetic and glassy behaviour, determining the regime of $\a$ giving the ferromagnetic threshold or the one of Corollary \ref{cor:Hopchaos} is an interesting open problem that we leave to future investigations. 

Finally, we mention that in the special case of a Hopfield model with patterns having independent Rademacher entries, we can strengthen Corollary \ref{cor:Hopchaos}. Essentially, a result of Talagrand from \cite{talahop} allows us to bypass the use of the Poincar\'e inequality, and obtain results up to the optimal critical line $\beta(1+\sqrt{\alpha})<1$ (recall Figure \ref{fig:crit-hop} for the comparison). We expect this result to be universal within the general class of pattern distributions considered here for the Hopfield model (i.i.d. symmetric entries with unitary variance and bounded $(4+\e)$-th moment), as in Corollary \ref{cor:Hopchaos}. However, since the focus of this work is on functional inequalities, we do not pursue further this direction here, but we give the statement (and the proof) for completeness. 
\begin{proposition} \label{prop:rademacherchaos}
	In the same setting of Corollary \ref{cor:Hopchaos}, suppose the collection $\{\xi^{(\mu)}\}_{\mu=1}^{N_2}$ is independently distributed as $\mathrm{Uniform}(\{-1,1\}^{N_1})$. Suppose further that $\beta(1+\sqrt{\alpha})<1$. Then, for all $k=o(\sqrt {N_1})$ 
	$$
	\E_J\left[\mathrm{TV}\left(\mathscr{G}^k,\zeta^{\otimes k}\right)\right]\xrightarrow{N_1\to \infty} 0\,. $$
\end{proposition}
\subsection{Notation}
We set
\be
\Xi:=\big[\xi^{(1)}\ \cdots\ \xi^{(N_2)}\big],\quad 
\xi^{(\mu)}\in\R^{N_1}\ \text{(column \(\mu\))},\quad 
\xi^{(i)}\in\R^{N_2}\ \text{(row \(i\))},\quad \label{eq:xifirst}
\ee
and
\be
\xi_i^{(\mu)}:=(\xi^{(\mu)})_i=\xi^{(i)}_\mu.
\ee
To avoid confusion, the Latin indices run always up to $N_1$ and the Greek indices up to $N_2$.
Clearly 
\be\label{eq:Xi}
J=\frac{1}{N_1}\Xi\Xi^\top\,
\ee
and we also put
\be\label{eq:Upsilon}
\Upsilon:=\frac{1}{N_1} \Xi^\top\Xi=\frac{1}{N_1}\sum_{i=1}^{N_1} \xi^{(i)}{\xi^{(i)}}^\top\,. 
\ee
We denote the largest (resp. the smallest) eigenvalue of the matrix $A$ by $\l_\pm (A)$. Moreover, $\l_\pm=\l_\pm (J)$.

We will denote expectation value always w.r.t. the measure: $\E_\Gi$, $\E_G$, etc. When a measure is defined with one or more labels, these will be systematically omitted in the notation for the expectation values, where no confusion can arise. 

We write
$$
\cov_\mu(f,g):=\E_\mu[fg]-\E_\mu[f]\E_\mu[g]\,. 
$$
For any $i\in[N]$ and $\s\in\{-1,1\}^N$, we set the flip operator $F_i\s$ to be an element of $\s\in\{-1,1\}^N$, such that $(F_i\s)_j=\s_j$ for all $j\neq i$ and $(F_i\s)_i=-\s_i$. 

Absolute constants are denoted by $c,C$ sometimes with subscripts and they depend only on the formula they appear. We write sometimes $X\lesssim Y$ to denote $X\leq CY$ and $X\simeq Y$ if $Y\lesssim X\lesssim Y$. 

$x=O(K)$ means that $|x|\lesssim K$, $x=\Omega(K)$ means that $|x|\gtrsim K$, $x=o(K)$ means that for all $\e>0$ $|x|\lesssim K^{1-\e}$.  

\subsection*{AI Disclaimer} Different large language models
 were used during the writing to generate the figures and to research the literature, as well as shortening the original proof of Theorem \ref{thm:propagation}. Everything else is the work by the authors, and most of the ideas originate from the PhD Thesis of A.P.

\subsection*{Acknowledgments} In the initial stage of this project, G.G. was partially supported by the NSERC Discovery Grant 2025: Spin glasses and applications. The authors are grateful to Youngtak Sohn and Ofer Zeitouni for some interesting discussions.


\section{Transference principles I: preliminaries}\label{section:transference0}

In this section we give some preliminary results, later used to prove Theorem \ref{thm:transfer} and Theorem \ref{thm:poincaretransfer}.  Recalling the definitions of the measures \eqref{eq:Gibbs} and \eqref{eq:gaussianmodel}, to lighten the notation, in this and in the next two sections we will sometimes write 
\[
\mathscr{G}:=\mathscr{G}_{\beta,h},\qquad
G:=G_{\beta,h}\,
\]
when they appear as a subscript.

Recall the notation from \eqref{eq:xifirst}. Our proof of Theorem \ref{thm:transfer} proceeds by considering the following joint law, whose density is
\begin{equation}\label{eq:joint}
	\Pi_{\b,h}(\sigma, z)\ \propto\
	\exp  \left(-\frac12\|z\|_2^2+\sqrt{\frac{\beta}{N_1}}\big\langle z, \Xi^\top\sigma\big\rangle +\meanv{\sigma,h} \right)
	\quad
\end{equation}
relative to the product of the uniform measure over $\{-1,1\}^{N_1}$ and the Lebesgue measure over $\R^{N_2}$.

A simple computation shows that the marginals of $\Pi_{\b,h}$ are precisely $\Gi_{\b,h}$ and $G_{\b,h}$. 
Clearly, every function $g\,:\,\{-1,1\}^{N_1}\to\R$ can be thought of as a function from $\{-1,1\}^{N_1}\times \R^{N_2}$ which is constant in $z$. Thus, 
\be
\E_{\Gi}[g]=\E_{\Pi}[g]\,.
\ee
Similarly, for every function $f\,:\,\R^{N_2}\to\R$
\be
\E_{G}[f]=\E_{\Pi}[f]\,.
\ee

Next, we give a simple result relating the averages by $\Gi_{\b,h}$ and by $G_{\b,h}$. To do so, we introduce the conditional marginals of $\Pi$ given $z$ and $\s$, denoted respectively by $\pi_z$ and $\pi_\s$. These are tilted measure: $\pi_z$ is a probability on $\{-1,1\}^{N_1}$ with mean $\tanh\parav{h+\sqrt{\frac{\b}{N_1}}\Xi z}$ and $\pi_\s$ is a Gaussian density over $\R^{N_2}$ with identity covariance and mean $\sqrt{\frac{\beta}{N_1}}\Xi^\top\sigma$.

\begin{lemma}\label{lemma:averageandentropy}
Let $f\,:\,\R^{N_2}\to\R$ and $g\,:\,\{-1,1\}^{N_1}\to\R$. It holds that
\be\label{eq:averages}
\E_\Gi[g]=\E_{z\sim G}[\E_{\pi_{z}}[g]]\,,\qquad \E_G[f]=\E_{\s \sim\Gi}[\E_{\pi_{\s}}[f]]\,.
\ee
Moreover, 
\bea
\Var_\Gi(g)&=&\E_G(\Var_{\pi_{z}}(g))+\Var_G(\E_{\pi_z}[g])\,,\label{eq:variancechainrule1}\\
\Var_G(f)&=&\E_\Gi(\Var_{\pi_{\s}}(f))+\Var_\Gi(\E_{\pi_\s}[f])\,.\label{eq:variancechainrule2}
\eea
and
\bea
\Ent_\Gi(g)&=&\E_G(\Ent_{\pi_{z}}(g))+\Ent_G(\E_{\pi_z}[g])\,,\label{eq:entropychainrule1}\\
\Ent_G(f)&=&\E_\Gi(\Ent_{\pi_{\s}}(f))+\Ent_\Gi(\E_{\pi_\s}[f])\,.\label{eq:entropychainrule2}
\eea
\end{lemma}
\begin{proof}
The identities in \eqref{eq:averages} follow by a direct computation through the law of total expectation. The identities \eqref{eq:variancechainrule1}, \eqref{eq:variancechainrule2} follow by \eqref{eq:averages} and the law of total variance and \eqref{eq:entropychainrule1}, \eqref{eq:entropychainrule2} follow by \eqref{eq:averages} and the entropy chain rule. 
\end{proof}

Next, we record a simple, yet important, bound concerning the conditional laws.
\begin{lemma}\label{lem:uniform conditional bounds}
	Let $z \in \R^{N_2}$ and $\sigma \in \{-1,1\}^{N_1}$. The following holds:
	\begin{enumerate}
		\item $C^{disc}_{\mathrm{GD-MLS}}(\pi_z) \leq 1$, and $C^{disc}_{\mathrm{Grad-LS}}(\pi_z) \leq 1$.
		\item  $C^{cont}_{\mathrm{LS}}(\pi_\s) = 2$.
	\end{enumerate}
\end{lemma}
\begin{proof}
$\pi_z$ is a product measure on $\{-1,1\}^{N_1}.$ For such measures it is straightforward to verify $C^{disc}_{\mathrm{GD-MLS}}(\pi_z) \leq 1$, see \cite{bobkov2006modified} for example. The same is also true for the $C^{disc}_{\mathrm{Grad-LS}}(\pi_z)$ as follows from \cite{baurschmidt2019simple}.
	
	Similarly, for fixed $\sigma$, we have that $\pi_\sigma$ is a Gaussian with identity covariance. Since adding a mean does not affect the log-Sobolev constant, we have $C^{cont}_{\mathrm{LS}}(\pi_{\s})=2$.
\end{proof}

For the sequel, we give a correlation inequality which follows from the sub-Gaussian tails of the conditional measure $\pi_z$. This is essentially \cite[Proposition 2.1]{bobkov2006subgaussian}. We spell out the exact details below.
\begin{lemma}\label{lem:subgaussbernoulli}
	Fix $z \in \R^{N_2}$ and define $\theta_i(z) := \sqrt{\frac{\beta}{N_1}}\meanv{z,\xi^{(i)}} + h_i.$ Then, for any $w \in \R^{N_1}$ and $g:\{-1,1\}^{N_1}\to \R_+$, we have
	\be\label{eq:subgaussbernoulli}
	\cov_{\pi_z}\left(g,\sum\limits_{i=1}^{N_1}w_i\left(\sigma_i - \tanh(\theta_i(z))\right)\right)^2\leq 2\E_{\pi_z}[g]\Ent_{\pi_z}[g]\sum\limits_{i=1}^{N_1}w_i^2\frac{\tanh(\theta_i(z))}{\theta_i(z)}.
	\ee \end{lemma}
	\begin{proof}
	The idea is that we can achieve a bound on the covariance in terms of the entropy by the Gibbs principle. For every probability $\mu$ we have
	$$\Ent_{\mu}(g) = \sup\limits_h \left(\E_{\mu}[gh]-\E_{\mu}[g]\log\left(\E_{\mu}[e^h]\right)\right).$$
	So, for every function $h$ with mean zero and $t\geq0$
	$$\Ent_{\mu}(g) \geq t\cov_{\mu}(g,h)-\E_{\mu}[g]\log\left(\E_{\mu}[e^{th}]\right).$$
	Assume now we have a bound for some $B\geq0$
	\be\label{eq:psi2h}
	\log\E_{\mu}[e^{th}]\leq Bt^2\,.
	\ee
	We get
	$$\Ent_{\mu}(g) \geq t\cov_{\mu}(g,h)-Bt^2\E_{\mu}[g]\,,$$
	that is 
	$$\cov_{\mu}(g,h)\leq t^{-1}\Ent_{\mu}(g) +Bt\E_{\mu}[g]\,.$$
	We now optimize over $t$ and get the bound
	\be\label{eq:bound-cov-ent}
	\cov_{\mu}(g,h)\leq2\sqrt{B\Ent_{\mu}(g)\E_{\mu}[g]}\,,
	\ee
	for every function $h$ with mean zero and satisfying \eqref{eq:psi2h}.
	
	Apply now \eqref{eq:bound-cov-ent} with $\mu=\pi_z$ and $h=\sum_{i=1}^{N_1} X_i(\sigma_i)$, where we put for brevity
	$$X_i(\sigma_i) = w_i(\sigma_i-\tanh(\theta_i(z)))\,.$$
	Clearly $\E_{\pi_z}[X_i]=0$ for every $i=1,\ldots,N_1$, thus $\E_{\pi_z}[h]=0$. Moroever $X(1) - X(-1) = 2w_i$ and defining $p_i := \mathbb{P}_{\pi_z}(\sigma_i = 1) = \frac{e^{\theta_i(z)}}{2\cosh(\theta_i(z))}$, and $q_i := 1-p_i$, we have
		$$p_i - q_i = \E_{\pi_z}[\sigma_i]= \tanh(\theta_i(z)) \ \text{ and }\ \log(p_i)-\log(q_i) = 2\theta_i(z).$$
		
		The above facts, along with \cite[Proposition 2.1]{bobkov2006subgaussian}, show that for every $t \in \R$,
		\be\label{eq:hi}
		\log\left(\E_{\pi_z}[\exp(tX_i(\sigma_i))]\right) \leq \squarev{\frac{\tanh(\theta_i(z))}{2\theta_i(z)}w_i^2}t^2\,. 
		\ee	
		Since $\pi_z$ is a product measure on $\{-1,1\}^{N_1}$, the inequality \eqref{eq:hi} yields 
		\eqref{eq:psi2h}. Combining that with \eqref{eq:bound-cov-ent} immediately gives \eqref{eq:subgaussbernoulli}. 
			\end{proof}


\section{Transference principles II: proof of Theorem \ref{thm:transfer}}\label{section:transference}

In this section we show Theorem \ref{thm:transfer}.
We separate the proof into two parts. We first prove a transference principle from the continuous model to the discrete model, and then go in the opposite direction. In both cases the proof relies on the form of the joint law $\Pi$, introduced in \eqref{eq:joint}.
	
	{\bf{Transference from the continuous LSI to the discrete Glauber MLSI:}}
	We first assume $C^{cont}_{\mathrm{LS}}(G_{\b,h}) <\infty$, and we will use it to bound $C^{disc}_{\mathrm{GD-MLS}}(\mathscr{G}_{\b,h})$.
	For this, fix a test function $g:\{-1,1\}^{N_1}\to \R_+$ and define \(A(z):=\E_{\pi_z}[g]\).
	By \eqref{eq:entropychainrule1} 
	\begin{equation}\label{eq:chain}
		\Ent_{\mathscr G}(g)
		=\E_G \big[\Ent_{\pi_z}(g)\big]+\Ent_G(A)\,.
	\end{equation}
	
	We focus on the second summand on the r.h.s. of \eqref{eq:chain}. Define 
	\bea
		X=X(\sigma,z)&:=&\nabla_z\log\pi_z(\sigma)
		=\sqrt{\frac{\beta}{N_1}}\sum_{i=1}^{N_1} \left(\sigma_i-\tanh\theta_i(z) \right) \xi^{(i)},\nn\\
		\theta_i(z)&:=&\sqrt{\frac{\beta}{N_1}}\langle\xi^{(i)},z\rangle+h_i.\nn
	\eea
	Then
	\be\label{eq:gradA}
		\nabla A(z)=\cov_{\pi_z}  \left(g,X \right).
	\ee
	Let $u\in\R^{N_2}$ be a unit vector and $w\in \R^{N_1}$ be defined by $w_i = \sqrt{\frac{\beta}{N_1}}\meanv{\xi^{(i)},u}$. We have
	\begin{equation}\label{eq:CS}
		\langle u,\nabla A(z)\rangle^2
		= \cov_{\pi_z}(g,\langle u,X\rangle)^2\,,
	\end{equation}
and
	$$\meanv{u,X} = \sum\limits_{i=1}^{N_1}(\sigma_i-\tanh(\theta_i(z)))w_i.$$
	Hence, applying Lemma \ref{lem:subgaussbernoulli} to \eqref{eq:CS} we see
	\bea 
	\langle u,\nabla A(z)\rangle^2 &\leq& 2\mathrm{Ent}_{\pi_z}(g)\E_{\pi_z}[g]\sum\limits_{i=1}^{N_1}\frac{\tanh(\theta_i(z))}{\theta_i(z)}w_i^2 \nn\\
	&\leq& 2\mathrm{Ent}_{\pi_z}(g)\E_{\pi_z}[g]\|w\|^2,\label{eq:bobkovineq}
	\eea
	where we have used $\frac{\tanh(x)}{x}\leq 1$.
	Furthermore,
	\bea 
		\sup_{\|u\|_2=1}\|w\|^2 &=&\sup_{\|u\|_2=1} \frac{\beta}{N_1}\sum_{i=1}^{N_1} \meanv{u,\xi^{(i)}}^2\nn\\
		& =&\sup_{\|u\|_2=1} \frac{\beta}{N_1}u^\top\left(\sum\limits_{i=1}^{N_1}\xi^{(i)}(\xi^{(i)})^\top\right)u \nn\\
		&=& \sup_{\|u\|_2=1} \beta\meanv{u,\Upsilon u}\nn\\
		&=& \beta \lambda_{\max}(\Upsilon)\,,\label{eq:operbound}
	\eea
	where $\Upsilon$ is as in \eqref{eq:Upsilon} and $\l_{\max}(\Upsilon)=\l_{\max}(J)=\l_{\max}$.
	Thus,
	\be\label{eq:boundNablaA}
	\|\nabla A(z)\|_2\leq 2\beta \mathrm{Ent}_{\pi_z}(g)\E_{\pi_z}[g]\lambda_{\max}\,.
	\ee	
	Applying the log-Sobolev inequality to $A(z) = \E_{\pi_z}[g]$ and combining \eqref{eq:boundNablaA}, we obtain
	\bea
		\Ent_G(A)\le \frac{1}{4}C^{cont}_{\ls}(G)
		\E_G \Big[\frac{\|\nabla A\|_2^2}{A}\Big]
		\nn\le\ \frac{1}{2}C^{cont}_{\ls}(G) \,\beta\, \lambda_{\max}
		\E_G \big[\Ent_{\pi_z}(g)\big].\nn
	\eea
	Thus, together with \eqref{eq:chain} we get
\begin{equation} \label{eq:intermediate}
		\Ent_\mathscr{G}(g) \leq \left(1+\frac{1}{2}C^{cont}_{\ls}(G)\beta\lambda_{\mathrm{max}}\right)\E_G[\Ent_{\pi_z}(g)].
\end{equation}
	In order to estimate the entropy term on the r.h.s. of \eqref{eq:intermediate}, we first observe that by Lemma~\ref{lem:uniform conditional bounds}, uniformly in $z$, 
	\begin{equation}\label{eq:disc-conditional}
		\Ent_{\pi_z}(g)\ \le\ \mathcal{E}^{\mathrm{GD}}_{\pi_z}(g,\log(g)).
	\end{equation}
	To average over $z$, we use the fact the Dirichlet form is concave with respect to mixtures of measures, as in \cite[Lemma B.1]{mikulincer2024stochastic}, and that $\mathscr G_{\b,h} = \int \pi_z dG_{\b,h}(z).$ Combining these facts, we arrive at
	\begin{equation}\label{eq:disc-avg}
		\E_G \big[\Ent_{\pi_z}(g)\big]\ \le\ \E_G\left[\mathcal{E}^{\mathrm{GD}}_{\pi_z}(g,\log(g))\right] \leq \mathcal{E}^{\mathrm{GD}}_{\mathscr{G}}(g,\log(g)).
	\end{equation}
	Plugging the estimate \eqref{eq:disc-avg} into \eqref{eq:intermediate}, we arrive at the desired bound
	$$ C^{disc}_{\mathrm{GD-MLS}}(\mathscr{G}_{\b,h})\leq 1+\frac{1}{2}C^{cont}_{\ls}(G_{\b,h})\beta\lambda_{\mathrm{max}}\,.$$
	
		{\bf{Transference from the continuous LSI to the discrete gradient LSI:}} The same proof which establishes the Glauber MLSI also applies almost verbatim to the discrete gradient LSI. Indeed, starting from \eqref{eq:intermediate} we again apply Lemma \ref{lem:uniform conditional bounds} to $\Ent_{\pi_z}(g)$, uniformly in $z$. Again invoking the law of total probability gives
		$$\E_G[\Ent_{\pi_z}(g)] \leq \sum\limits_{i=1}^{N_1}\E_G\left[\E_{\pi_z}\left[|\nabla_i\sqrt{g}|^2\right]\right] = \sum\limits_{i=1}^{N_1}\E_\mathscr{G}\left[|\nabla_i\sqrt{g}|^2\right],$$
		and we conclude the proof in the same way.
		
		{\bf{Transference from the discrete model to the continuous model:}} We now prove the reverse implication using a similar approach. Let $f: \R^{N_2}\to\R_+$. Lemma \ref{lemma:averageandentropy} gives
		\begin{equation}\label{eq:discchain}
			\Ent_{G}(f) = \E_\mathscr{G} \left[\Ent_{\pi_\s}(f)\right] + \Ent_{\mathscr{G}}(D),		\end{equation}
		where $D(\sigma) = \E_{\pi_\sigma}[f].$
		Again, we first handle the term containing $D(\sigma)$. By the log-Sobolev inequality for $\mathscr{G}_{\b,h}$, we have (recall \eqref{eq:Diri-Glauber})
		\begin{align} \label{eq:discentbound}
			\Ent_{\mathscr{G}}(D) &\leq C^{disc}_{\mathrm{GD-MLS}}(\mathscr{G}_{\b,h})\mathcal{E}_{\mathscr G}(D,\log(D)) \nonumber\\
			&= C^{disc}_{\mathrm{GD-MLS}}(\mathscr{G}_{\b,h})\sum_{i=1}^{N_1}\E_\Gi\squarev{(\nabla^d D)_i(\nabla^d\log D)_i\eta_i}.
		\end{align}
		For any $\sigma \in \{-1,1\}^{N_1}$ and $i\in[N_1]$ we define
		\be\label{eq:Delta}\Delta^{(i)}(\sigma):= \sqrt{\frac{\beta}{N_1}}\Xi^\top\left(\sigma - F_i\sigma\right) =2\sigma_i\sqrt{\frac{\beta}{N_1}} \xi^{(i)}.\ee
		
		We will show below that
		\begin{align} \label{eq:Ddiffbound}
			&(\nabla^d D)_i(\nabla^d\log D)_i \nonumber\\
			&\leq \frac{2\beta}{N_1}e^{\frac{\|\Delta^{(i)}(\sigma)\|_2^2}{4}}\left(\E_{\pi_\s}\left[\frac{\meanv{\xi^{(i)},\nabla f}^2}{f}\right] + \E_{\pi_{F_i\s}}\left[\frac{\meanv{\xi^{(i)},\nabla f}^2}{f}\right]\right)\,.
		\end{align}
		We defer the derivation of \eqref{eq:Ddiffbound} and first use it to finish the proof.
		Clearly,
		\be
		\|\Delta^{(i)}(\sigma)\|_2^2=4\b\frac{\|\xi^{(i)}\|_2^2}{N_1}\,. 
		\ee
		So, first of all, we estimate
		\bea
		\max_{i\in[N_1]} \frac{\|\xi^{(i)}\|_2^2}{N_1}&=& \max_{i\in[N_1]}\max_{\|u\|_2=1} \frac{\meanv{u,\xi^{(i)}}^2}{N_1}\nn\\
		&\leq& \max_{\|u\|_2=1} \sum_{i\in[N_1]}\frac{\meanv{u,\xi^{(i)}}^2}{N_1}\leq \l_{\max}, \label{eq:boundDelta0}
		\eea
		thus
		\be\label{eq:boundDelta1}
		\max_{i\in[N_1]}\|\Delta^{(i)}(\sigma)\|_2^2\leq 4\l_{\max}\b\,. 
		\ee
		
		Second, we use that for every function $g\,:\,\{-1,1\}^{N_1}\to\R_+$
		\be\label{eq:derrek}
		\E_\Gi[\eta_i g]\leq \E_\Gi[g]\,,\qquad \E_\Gi[\eta_i (g\circ F_i)]=\E_\Gi[\eta_i g]\,,
		\ee
		that is $\eta_i$ is bounded and $F_i$ leaves $\E_\Gi[\eta_i(\cdot)]$ invariant. 
		
		Combining (\ref{eq:discentbound}), (\ref{eq:Ddiffbound}), \eqref{eq:boundDelta1} and \eqref{eq:derrek} we arrive at
		\begin{align*}
			\Ent_{\mathscr{G}}(D) &\leq 4C^{disc}_{\mathrm{GD-MLS}}e^{\beta\lambda_{\max}}\E_\Gi\squarev{\E_{\pi_\s}\left[\frac{\beta}{N_1}\sum\limits_{i=1}^{N_1}\frac{\meanv{\xi^{(i)},\nabla f}^2}{f}\right]}\\
			&\leq 4C^{disc}_{\mathrm{GD-MLS}}\beta\lambda_{\max}e^{\beta\lambda_{\max}}\E_\Gi\squarev{\E_{\pi_\s}\left[\frac{\|\nabla f\|^2}{f}\right]}\\
			&=  4C^{disc}_{\mathrm{GD-MLS}}\beta\lambda_{\max}e^{\beta\lambda_{\max}}\E_{G}\left[\frac{\|\nabla f\|^2}{f}\right].
		\end{align*}
		The second inequality uses the definition of $\Upsilon$ in \eqref{eq:Upsilon} and the fact that $\lambda_{\max}(\Upsilon)=\lambda_{\max}(J)=\lambda_{\max}$, the last equality is \eqref{eq:averages} (as $f$ is only a function of $z$).
		
		On the other hand, by Lemma \ref{lem:uniform conditional bounds}, we have uniformly in $\sigma$,
		$$\E_{\mathscr{G}}\left[\Ent_{\pi_\sigma}(f)\right] \leq \frac{1}{2}\E_{\mathscr{G}}\left[\E_{\pi_\sigma}\left[\frac{\|\nabla f\|^2}{f}\right]\right] =\frac{1}{2}\E_{G}\left[\frac{\|\nabla f\|^2}{f}\right].$$
		Combining the above displays into \eqref{eq:discchain} yields
		$$\Ent_{G}(f) \leq \left(\frac{1}{2} + 4C^{disc}_{\mathrm{GD-MLS}}\beta\lambda_{\max}e^{\beta\lambda_{\max}}\right)\E_{G}\left[\frac{\|\nabla f\|^2}{f}\right].$$
		Equivalently, $C_{\mathrm{LS}}^{cont}(G_{\b,h})\leq 2 + 16C^{disc}_{\mathrm{GD-MLS}}\beta\lambda_{\max}e^{\beta\lambda_{\max}}$.
		
		Thus, we are only left with showing \eqref{eq:Ddiffbound}. This is done via an interpolation argument. 
		We define 
		$$
		M_t := \sqrt{\frac{\b}{N_1}}\parav{(1-t)\Xi^\top\s + t \Xi^\top F_i\s}$$
		and
		\be\label{eq:pisigmat}
		\pi_{\s,t}(z) := \pi^{1-t}_\s(z)\pi^{t}_{F_i\s}(z)e^{\frac{t(1-t)}{2}\|\Delta^{(i)}(\s)\|_2^2}\,.
		\ee
		Note that $\pi_{\s,t}$ is a Gaussian density with unitary variance and mean $M_t$. In particular $\pi_{\s,0}=\pi_{\s}$ and $\pi_{\s,1}=\pi_{F_i\s}$.
		We also set
		$D(\s,t) := \E_{\pi_{\s,t}}[f].$ A standard computation with Gaussian densities shows
		\begin{align} \label{eq:Dderv} 
			\partial_t D(\s,t) &= \frac{1}{\sqrt{2\pi}^{N_2}}\frac{d}{dt}\int f(x)e^{-(x-M_t)^2/2}dx\nn\\ 
			&=\frac{1}{\sqrt{2\pi}^{N_2}}\int \meanv{M'_t,(x-M_t)}f(x)e^{-(x-M_t)^2/2}dx\nonumber\\
			&=\frac{1}{\sqrt{2\pi}^{N_2}}\int \langle M_1-M_0,\nabla f\rangle e^{-(x-M_t)^2/2}dx\nn\\
			&= \E_{\pi_{\s,t}}\left[\langle M_1-M_0,\nabla f\rangle\right]\nn\\
			&= \E_{\pi_{\s,t}}\left[\meanv{-\D^{(i)}(\s),\nabla f}\right]\,,
		\end{align}
		where the third equality uses Gaussian integration by parts and the fact that $M_t$ is affine.
		Thus, by applying Cauchy-Schwartz, 
		\begin{align*}
			|(\nabla^d D)_i(\s)|^2&=(D(\s,1) - D(\s,0))^2 \nn\\
			&= \left(\int\limits_0^1\E_{\pi_{\s,t}}\left[\langle \Delta^{(i)}(\sigma),\nabla f\rangle\right]dt\right)^2 \\
			&\leq\left(\int_0^1\E_{\pi_{\s,t}}[f]dt\right)\left(\int\limits_0^1\E_{\pi_{\s,t}}\left[\frac{\langle \Delta^{(i)}(\sigma),\nabla f\rangle^2}{f}\right]dt\right)\,.
		\end{align*}
		Let $\phi$ be a non-negative test function. Starting by \eqref{eq:pisigmat}, by applying H\"older's inequality and integrating over $t$, 
		\begin{align} \label{eq:generalgeommean}
			 \int_0^1\E_{\pi_{\s,t}}[\phi]dt& \leq e^{\frac{1}{8}\|\Delta(\sigma)\|_2^2}\int\limits_0^1\E_{\pi_\s}[\phi]^t\E_{\pi_{F_i\s}}^{1-t}[\phi]dt\nn\\
			 &= e^{\frac{1}{8}\|\Delta(\sigma)\|_2^2} \frac{\E_{\pi_{F_i\s}}[\phi]- \E_{\pi_{\s}}[\phi]}{\log(\E_{\pi_{F_i\s}}[\phi])- \log(\E_{\pi_\s}[\phi])}.
		\end{align}
		First apply to $\phi = f$ and obtain,
		\begin{align*}
			\int_0^1\E_{\pi_{\s,t}}[f]dt &\leq  e^{\frac{1}{8}\|\Delta(\sigma)\|_2^2}\frac{\E_{\pi_{F_i\s}}[f]- \E_{\pi_{\s}}[f]}{\log(\E_{\pi_{F_i\s}}[f])- \log(\E_{\pi_\s}[f])}\nn\\
 &= e^{\frac{1}{8}\|\Delta(\sigma)\|_2^2}\frac{(\nabla^d D)_i(\s)}{(\nabla^d\log D)_i(\s) }.
		\end{align*}
		Then, apply to $\phi = \frac{\langle \Delta^{(i)},\nabla f\rangle^2}{f}$ and use that if $x,y\geq 0$, then $\frac{x - y}{\log(x) - \log(y)}\leq \frac{x+y}{2}$, so that
		$$	\int\limits_0^1\E_{\pi_{\s,t}}\left[\frac{\langle \Delta^{(i)},\nabla f\rangle^2}{f}\right]dt \leq \frac{1}{2}e^{\frac{1}{8}\|\Delta(\sigma)\|_2^2}\left(\E_{\pi_\s}\left[\frac{\langle \Delta(\sigma),\nabla f\rangle^2}{f}\right]+\E_{\pi_{F_i\s}}\left[\frac{\langle \Delta(\sigma),\nabla f\rangle^2}{f}\right]\right).$$
		We can now combine the above inequalities and deduce (recall \eqref{eq:Delta})
		\begin{align*}
			(\nabla^d D)_i(\nabla^d\log D)_i&\leq \frac{1}{2}e^{\frac{1}{4}\|\Delta(\sigma)\|_2^2} \left(\E_{\pi_\s}\left[\frac{\langle \Delta(\sigma),\nabla f\rangle^2}{f}\right]+\E_{\pi_{F_i\s}}\left[\frac{\langle \Delta(\sigma),\nabla f\rangle^2}{f}\right]\right)\\
			&\leq 2e^{\frac{1}{4}\|\Delta(\sigma)\|_2^2}\frac{\beta}{N_1} \left(\E_{\pi_\s}\left[\frac{\langle \xi^{(i)},\nabla f\rangle^2}{f}\right]+\E_{\pi_{F_i\s}}\left[\frac{\langle  \xi^{(i)},\nabla f\rangle^2}{f}\right]\right),
		\end{align*}
		that is \eqref{eq:Ddiffbound}, and the proof is concluded.

\

\begin{remark}
We remark that under the additional information that 
		$$
		\max_{i\in[N_1]}\|\xi^{(i)}\|_2^2\lesssim N_2
		$$
		with probability going to one as $N_1\to\infty$, we get the bound
		$$
		\max_{i\in[N_1]}\|\Delta^{(i)}(\sigma)\|_2^2\lesssim4\a\b\,. 
		$$
		For instance in the Hopfield model where the $\xi^{(i)}$ are i.i.d. vectors with i.i.d. components this improves on \eqref{eq:boundDelta1} since $\l_{\max}=4\sqrt\a$. However we choose to work with the bound \eqref{eq:boundDelta1} in the proof above, without having to add extra assumptions.
\end{remark}


\section{Transference principles III: proof of Theorem \ref{thm:poincaretransfer}}\label{section:transferenceIII}

We give in this section the proof of the transference principles for the Poincar\'e inequality, which follows in similar footsteps.

	{\bf{Transference from the continuous PI to the discrete Glauber PI:}}
	We assume that $G_{\b,h}$ satisfyes a Poincar\'e inequality with constant $C^{cont}_P(G_{\b,h})$.
	Let $g:\{-1,1\}^{N_1}\to \R$ and define
 $A(z):=\E_{\pi_z}[g]$. By \eqref{eq:variancechainrule1},
	\begin{equation}\label{eq:totalvar}
		\Var_{\mathscr G}(g)
		=\E_G \big[\Var_{\pi_z}(g)\big]+\Var_G(A).
	\end{equation}
	The Poincar\'e inequality for $G_{\b,h}$ yields
	\be\label{eq:Poi1} \Var_G(A) \leq C_{\mathrm{P}}^{cont}(G)\E_G\left[\|\nabla A\|^2\right]\,. \ee
	To bound the r.h.s., we recall from the previous proof 
	\bea
		X&=&
		\sqrt{\frac{\beta}{N_1}}\sum_{i=1}^{N_1} \left(\sigma_i-\tanh\theta_i(z) \right) \xi^{(i)},\nn\\
		\theta_i(z)&=&\sqrt{\frac{\beta}{N_1}}\langle\xi^{(i)},z\rangle+h_i.\nn
	\eea
	Note that, for fixed $\xi^{(1)},\ldots, \xi^{(N_1)}$, $X$ is the sum of centred independent r.vs under $\pi_z$.
	From \eqref{eq:CS}, it follows that
	\bea
	\|\nabla A\|_2^2&=&\max_{\|u\|_2=1}\cov_{\pi_z}(g,\meanv{u,X})^2\nn\\
	&\leq&\Var_{\pi_z}(g)\max_{\|u\|_2=1}\Var_{\pi_z}(\meanv{u,X})\nn\\
	&=&\Var_{\pi_z}(g)\max_{\|u\|_2=1}\E_{\pi_z}[\meanv{u,X}^2]\,,
	\eea
	by the Cauchy-Schwarz inequality (since $X$ is centred). Moreover, since $\pi_z$ is a product measure and 
	\bea
	\max_{\|u\|_2=1}\E_{\pi_z}[\meanv{u,X}^2]&=&\max_{\|u\|_2=1}\frac{\b}{N_1}\sum_{i=1}^{N_1}\meanv{u,\xi^{(i)}}^2(1-\tanh^2(\theta_i(z)))\nn\\
	&\leq&\max_{\|u\|_2=1}\frac{\b}{N_1}\sum_{i=1}^{N_1}\meanv{u,\xi^{(i)}}^2
	\leq\b\l_{\max}\,. \label{eq:see}
	\eea
	Thus,
	\be
	\E_G\left[\|\nabla A\|^2\right]\leq \b\l_{\max}\E_G[\Var_{\pi_z}(g)]\,, 
	\ee
	which along with \eqref{eq:totalvar}, (\ref{eq:Poi1}) gives
	\bea
	\Var_{\mathscr G}(g) &\leq& (1+\b\l_{\max}C_{\mathrm{P}}^{cont}(G))\E_G[\Var_{\pi_z}(g)]\nn\\
	&\leq& (1+\b\l_{\max}C_{\mathrm{P}}^{cont}(G))\E_{G}[\mathcal{E}^{\mathrm{GD}}_{\pi_z}(g)]\nn\\
	&\leq& (1+\b\l_{\max}C_{\mathrm{P}}^{cont}(G))\mathcal{E}^{\mathrm{GD}}_{\mathscr{G}}(g)\nn\,.
	\eea
	In the second bound we used that a modified log-Sobolev inequality implies a Poincar\'e inequality and Lemma \ref{lem:uniform conditional bounds} and the last line is again concavity of the Dirichlet form, as in \eqref{eq:disc-avg}.%

{\bf{Transference from the discrete gradient PI to the continuous model:}}	
Let $f:\R^{N_2}\to \R$ with $\E_G[f]=0$. By (\ref{eq:variancechainrule2}),
\begin{equation}\label{eq:totalvar2}
	\Var_G(f) = \E_{\mathscr{G}}\left[\Var_{\pi_\s}(f)\right] + \Var_\Gi(D),
\end{equation}
where $D(\s) := \E_{\pi_\s}\left[f\right]$. By the Poincar\'e inequality
\begin{equation} \label{eq:poincareonD}
	\Var_{\mathscr{G}}(D) \leq C_{\mathrm{Grad-P}}^{disc}(\mathscr{G})\sum\limits_{i=1}^{N_1}\E_{\mathscr{G}}\left[(\nabla^d D)_i^2\right].
\end{equation}
We have
\be \label{eq:discgrad-rep}
(\nabla^d D)_i=\E_{\pi_{\s}}\squarev{f\parav{\frac{\pi_{F_i\s}}{\pi_{\s}}-1}}\,
\ee
 for which we note that  $\E_{\pi_{\s}}\squarev{\parav{1-\frac{\pi_{F_i\s}}{\pi_{\s}}}}=0$.
Let now
\be\label{eq:delta2ndtime}
\D^{(i)}:=-2\sqrt{\frac{\b}{N_1}}\s_i\xi^{(i)}\,,\quad i\in[N_1]\nn\,. 
\ee
Since, for any $i \in [N_1]$, both $\pi_\s$ and $\pi_{F_i\s}$ are Gaussians with identity covariance, a standard calculation gives for $i,j \in [N_1]$,
\be
\mathrm{Cov}_{\pi_\s}\parav{\frac{\pi_{F_i\s}}{\pi_{\s}}, \frac{\pi_{F_j\s}}{\pi_{\s}}} = e^{\meanv{\Delta^{(i)}, \Delta^{(j)}}}-1=e^{\frac{4\b\s_i\s_j}{N_1}\meanv{\xi^{(i)}, \xi^{(j)}}}-1 \leq e^{4\b\lambda_{\max}}-1\nn\,.
\ee
Thus, if $M$ is the matrix with entries $M_{ij} := \mathrm{Cov}_{\pi_\s}\parav{\frac{\pi_{F_i\s}}{\pi_{\s}}, \frac{\pi_{F_j\s}}{\pi_{\s}}}$, and $L$ is the matrix with entries $L_{ij} = \s_i\s_j\frac{4\beta}{N_1}\meanv{\xi^{(i)}, \xi^{(j)}}$, then
\begin{align*}
	\|M\|_{\mathrm{op}} =\left\|\sum_{k\geq1}\frac{1}{k!} L^{\circ k} \right\|_{\mathrm{op}}
\leq
	\sum_{k\geq1}\frac{1}{k!}
	\left\|
	L^{\circ k}
	\right\|_{\mathrm{op}}
	\leq
	\sum_{k\geq1}\frac{(4\b\lambda_{\max})^k}{k!}
	=e^{4\b\lambda_{\max}}-1,
\end{align*}
	where we use $L^{\circ k}$ to denote the Hadamard power of $L$, i.e. taking powers per entry. Using \eqref{eq:discgrad-rep} and the Cauchy--Schwarz inequality, we obtain
	\begin{align*}
		\sum_i |(\nabla^dD)_i|^2
		&=
		\sup_{\|a\|_2=1}
		\left(
		\mathbb E_{\pi_\s}\left[
		(f-\mathbb E_{\pi_\s}[f])
		\sum_i a_i
		\left(\frac{\pi_{F_i\s}}{\pi_\s}-1\right)
		\right]
		\right)^2\\
		&\leq
		\mathrm{Var}_{\pi_\s}(f)
		\sup_{\|a\|_2=1}a^\top Ma\\
		&\leq
		\left(e^{4\b\lambda_{\max}}-1\right)
		\mathrm{Var}_{\pi_\s}(f).
	\end{align*}
	
The above then gives 
\be
\sum_{i=1}^{N_1}\E_\Gi\squarev{(\nabla^d D)_i^2}\leq \parav{e^{4\b\l_{\max}}-1}\E_\Gi\squarev{\Var_{\pi_\s}(f)}\nn\,. 
\ee
Plugging that into (\ref{eq:poincareonD})
\be
\Var_{\mathscr{G}}(D) \leq C_{\mathrm{Grad-P}}^{disc}(\mathscr{G})\parav{e^{4\b\l_{\max}}-1}\E_{\Gi}[\Var_{\pi_\s}(f)]\nn\,
\ee
and combining with \eqref{eq:totalvar2}
\be
\Var_G(f)\leq \parav{1+C_{\mathrm{Grad-P}}^{disc}(\mathscr{G})\parav{e^{4\b\l_{\max}}-1}}\E_{\Gi}[\Var_{\pi_\s}(f)]\nn\,.
\ee
We conclude observing that
\be
\E_{\Gi}[\Var_{\pi_\s}(f)]\leq \E_{\Gi}[\E_{\pi_\s}[\|\nabla f\|_2^2]]=\E_{G}[\|\nabla f\|_2^2]\nn\,,
\ee
where we used in the first bound the Poincar\'e inequality for $\pi_\s$, which we remind the reader is just a tilted Gaussian measure with unitary variance, see Lemma \ref{lem:uniform conditional bounds}, and in the second bound the second identity in \eqref{eq:averages}.

%
%


\section{Log-Sobolev inequalities I: Proof of Theorem \ref{theorem:LSI}}\label{section:LSI}

Here we prove a log-Sobolev inequality for the class of spin models under investigation in different regimes, namely either for small $\b$ compared to the spectral width of the matrix $J$, or for $\|h\|_2\simeq \sqrt{N_1}\log N_1$. In doing so, we prove Theorem \ref{theorem:LSI}, that is obtained combining the subsequent Proposition \ref{prop:logconc} and Proposition \ref{cor:fieldmlsi}. 

First of all, we deal with the case $h=0$.

\begin{proposition}\label{prop:logconc}
Assume $\b\l_{\max}<1$ and $h\in \R^{N_1}$. We have
\bea
C_{\rm{GD-MLS}}(\Gi_{\b,h})&\leq& 1+\frac{4\b\l_{\max}}{1-\b\l_{\max}}\label{eq:logconc1}\\
C_{\rm{Grad-LS}}(\Gi_{\b,h})&\leq& 1+\frac{4\b\l_{\max}}{1-\b\l_{\max}}\,. \label{eq:logconc2}
\eea
\end{proposition}
\begin{proof}
Let us write 
$$
G_{\b,h}=\frac{e^{\psi(z)}}{Z_{\b,h}}\,, 
$$
where
\be
\psi(z):=-\frac{\|z\|_2^2}{2}+\sum_{i=1}^{N_1}\log\cosh\parav{\sqrt{\frac{\b}{N_1}}(\Xi z)_i + h_i}%
\ee
Let $\Hess_\psi(z)$ denote the Hessian of $\psi$ at $z$. For $u\in\R^{N_2}$ with $\|u\|_2=1$,
\be\label{eq:hessiano}
D^2(z,u):=\langle u,\Hess_\psi(z)u\rangle
=-1+\frac{\beta}{N_1}\sum_{i=1}^{N_1}\Bigl(1-\tanh^2\Bigl(\sqrt{\frac{\beta}{N_1}}\meanv{\xi^{(i)},z} + h_i\Bigr)\Bigr)\meanv{\xi^{(i)},u}^2.
\ee
Using $0\le 1-\tanh^2(\cdot)\le 1$, for all the unitary vectors $u$
\bea
D^2(z,u)&\leq& -1+\frac{\beta}{N_1}\sum_{i=1}^{N_1}\meanv{\xi^{(i)},u}^2\nn\\
&\leq&-1+\b\l_{\max}(\Upsilon)=-1+\b\l_{\max}\,.
\eea
The last inequality must be understood to hold with large probability if the matrix $J$ is random. Therefore by our assumptions the Hessian is negative definite and thus the measure $G_{\b,h}$ is log-concave if $\b\l_{\max}<1$. Then, by the Bakry-Emery criterion \cite{bakry}, we have
\be
C_{\rm{LS}}(G_{\b,h})\leq \frac{2}{1-\b\l_{\max}}
\ee
and we obtain the assertion by Theorem \ref{thm:transfer}. 
\end{proof}

To deal with the large $h$ case, we shall use the following result from \cite{chen2021dimension}.

\begin{theorem}[\textnormal{\cite[Theorem 2]{chen2021dimension}}] \label{thm:mixtureLSI}
	Let $X$ be a random variable on $\R^{N_2}$ such that 
	$$C_{\mathrm{SG}} := \E\left[e^{2\|X-X'\|^2}\right]<\infty,$$
	where $X'$ is an independent copy of $X$. 
	Let $g$ be an independent standard Gaussian vector in $\R^{N_2}$ and $\mu$ denote the distribution of $g + X$.
	Then,
	$$C_{\mathrm{LS}}^{cont}(\mu) \leq (12 + 6C_{\mathrm{SG}})(1+\log(C_{\mathrm{SG}})).$$
\end{theorem}
Using Theorem \ref{thm:mixtureLSI} we can now derive a general condition for a field to ensure that the Gaussian model (\ref{eq:gaussianmodel}) satisfies a log-Sobolev inequality, by interpreting it as a a regular Gaussian mixture.

\begin{proposition}\label{cor:fieldmlsi}
	Assume that $\b\geq0$ and $h\in\R^{N_1}$ be such that
\be\label{eq:largeHAss2}
\min_{i}|h_i|+\b\sign(h_i)\sum_{j=1}^{N_1}J_{ij}\sign (h_j)\geq 5\b \l_{\max}+\frac12\log(2N_1)\,.
\ee
Then,
\bea
C_{\rm{GD-MLS}}(\Gi_{\b,h})&\leq& 1+30\b\l_{\max}\,,\label{eq:largeh1-2}\\
C_{\rm{Grad-LS}}(\Gi_{\b,h})&\leq& 1+30\b\l_{\max}\,. \label{eq:largeh2-2}
\eea
\end{proposition}

\begin{proof}
We have
\bea
G_{\beta,h}(z)&=&\frac{1}{Z_{\beta,h}}\exp\parav{-\frac{\|z\|_2^2}{2}+\sum_{i=1}^{N_1}\log\cosh\parav{\sqrt{\frac{\b}{N_1}}\Xi^{(i)} z+h_i}}\nn\\
&=&\frac{1}{2^{N_1}Z_{\beta,h}}\sum_{\s\in\{-1,1\}^{N_1}}\exp\parav{-\frac{\|z\|_2^2}{2}+\sqrt{\frac{\b}{N_1}}\meanv{\Xi^\top\s, z}+\sum_{i=1}^{N_1}h_i\s_i}\nn\\
&=&\frac{1}{\sqrt{2\pi}^{N_2}}\sum_{\s\in\{-1,1\}^{N_1}}\exp\parav{-\frac{\|z-\sqrt{\frac{\b}{N_1}}\Xi^\top\s\|_2^2}{2}}\Gi_{\beta,h}(\s)\,,
\eea
that is $G_{\beta,h}$ is the distribution of the convolution of the law of $\sqrt{\frac{\b}{N_1}}\Xi^T\s$ under $\Gi_{\beta,h}$ and a standard Gaussian distribution in $\R^{N_2}$. Moreover in the forthcoming Lemma \ref{prop:fieldLSI} we show that
\be
\E_{\Gi\otimes\Gi}\squarev{e^{\frac{2\b}{N_1}\|\Xi^\top (\s-\s')\|_2^2}}<e\,,
\ee
under (\ref{eq:largeHAss2}). Therefore Theorem \ref{thm:mixtureLSI} implies that
	$$	C^{cont}_{\mathrm{LS}}(G_{\beta,h})\leq 60,$$
	and the final result is now a consequence of Theorem \ref{thm:transfer}.
\end{proof}

\begin{lemma}\label{prop:fieldLSI}
	Assume that $h \in \R^{N_1}$ is such
	\be\label{eq:largeHAss3}
\min_{i}|h_i|+\b\sign(h_i)\sum_{j=1}^{N_1}J_{ij}\sign (h_j)\geq 5\b \l_{\max}+\frac12\log(2N_1)\,.
\ee
	Then, 
	\be
\E_{\Gi\otimes\Gi}\squarev{e^{\frac{2\b}{N_1}\|\Xi^\top (\s-\s')\|_2^2}}<e\,. 
\ee
\end{lemma}

\begin{proof}
	Let us fix the configuration $s\in\{-1,1\}^{N_1}$ such that $s_i=\sign h_i$, $i\in[N_1]$ and set
 	$$
	F(\sigma)=\{i:\sigma_i\neq s_i\}\,. 
	$$
	We have for all $\s\in\{-1,1\}^{N_1}$
	\be
	\frac1{N_1}\|\Xi^\top (\s-s)\|_2^2=4\sum_{i,j\in F} J_{ij} s_is_j\leq 4\l_+|F(\s)|\,.
	\ee
	Thus, for all $\s,\s'\in\{-1,1\}^{N_1}$
	\be
	\frac2{N_1}\|\Xi^\top (\s-\s')\|_2^2\leq \frac2{N_1}\|\Xi^\top (\s-s)\|_2^2+\frac2{N_1}\|\Xi^\top (\s'-s)\|_2^2\leq 8\l_+|F(\s)|+8\l_+|F(\s')|\,,
	\ee
	whence
	\be\label{eq:quadra}
	\E_{\Gi\otimes\Gi}\squarev{e^{\frac{2\b}{N_1}\|\Xi^\top (\s-\s')\|_2^2}}\leq \E_{\Gi}\squarev{e^{8\b\l_+|F(\s)|}}^2\,. 
	\ee
	We write
	\bea
	\E_{\Gi}\squarev{e^{8\b\l_+|F(\s)|}}&=&\sum_{r=0}^{N_1}e^{8\b\l_+r}\sum_{\s\in\{-1,1\}^{N_1}}\Gi(\s) 1_{\{|F(\s)|=r\}}\nn\\
	&=& \Gi(s)\sum_{r=0}^{N_1}e^{8\b\l_+r}\sum_{\s\in\{-1,1\}^{N_1}}\frac{\Gi(\s)}{\Gi(s)}1_{\{|F(\s)|=r\}}\label{eq:plugin}\,. 
	\eea
	Starting by
	\be\label{eq:grossa}
	\frac{\mathscr{G}(\sigma)}{\Gi(s)}=e^{\frac{\b}{2}\meanv{\sigma,J\sigma}-\frac{\b}{2}\meanv{s,Js}+\meanv{h,\sigma-s}}\,,\ee
	we compute
	\be
	\frac{1}{2}\meanv{\sigma,J\sigma}-\frac{1}{2}\meanv{s,Js}
	=-2\meanv{P_{F(\s)}s,P_{F(\s)}Js}+2\meanv{ P_{F(\s)}s,JP_{F(\s)}s}
	\ee
	(recall that $(P_F\s)_i=\s_i$ if $i\in F$ and zero otherwise). 
	Bounding the second summand on the r.h.s., we have
	\be
\frac{1}{2}	\meanv{\sigma,J\sigma}-\frac{1}{2}\meanv{s,Js}\leq-2\sum_{i\in F(\s)}s_i(Js)_i+2\lambda_{\max}|F(\s)|\,.
	\ee
	In addition,
	$$
	\meanv{h,\sigma-s}=-2\sum_{i\in F(\s)}h_is_i=-2\sum_{i\in F(\s)}|h_i|\,.
	$$
	Therefore, combining the last two displays and (\ref{eq:grossa}),
	\bea
	\frac{\mathscr{G}(\sigma)}{\Gi(s)}&\leq& e^{2\beta\lambda_{\max}|F(\s)|-2\sum_{i\in F(\s)}\parav{|h_i|+\beta s_i(Js)_i}}\nn\\
	&\leq&e^{2|F(\s)|\parav{-4\b\l_{\max}-\frac12\log2N_1}}\,,\label{eq:stelle}
	\eea
	where we used (\ref{eq:largeHAss3}) in the last line. Moreover, 	if $h$ is large enough, then $\Gi(s)$ is close to one, so bounding $\Gi(s)\leq 1$ is not too wasteful. Plugging that and (\ref{eq:stelle}) into \eqref{eq:plugin}, we get
	\bea
	\E_{\Gi}\squarev{e^{16\b\l_+|F(\s)|}}&\leq& \sum_{r=0}^{N_1}\frac{1}{(2N_1)^r}\sum_{\s\in\{-1,1\}^{N_1}}1_{\{|F(\s)|=r\}}\nn\\
	&=&\sum_{r=0}^{N_1}\binom{N_1}{r}\frac{1}{(2N_1)^r}\nn\\
	&=&\parav{1+\frac{1}{2N_1}}^{N_1}\leq \sqrt e\,. 
	\eea
	Combining with (\ref{eq:quadra}) we obtain the result. 
\end{proof}


\section{Log-Sobolev inequalities II: special examples}\label{section:Hop-CW}

The results of the previous section show that for any Ising model, we can include an external field of norm roughly $\sqrt{N_1}\log(N_1)$ to guarantee it satisfies modified log-Sobolev inequality with a dimension-free constant. 
Here we dedicate our attention to dealing with two simple examples of interest, that is the Hopfield model with sub-linear many patterns and the random field Curie Weiss model. For both models we show a log-Sobolev inequality for values of $\beta$ that can be arbitrarily large depending on $h$, so proving Proposition \ref{prop:CW} and Proposition \ref{prop:Hop}. The general strategy will be showing a log-Sobolev inequality for the Gaussian model and then use Theorem \ref{thm:transfer} to transfer it to the discrete case. 

\subsection{The Curie-Weiss model in a random field} \label{sec:CWproof}
Now we shall focus on the Curie-Weiss model. For $\beta > 0$ and $h \in \R^{N_1}$, consider the Curie-Weiss Gibbs measure, with density
$$
\mathscr{G}^{\mathrm{CW}}_{\beta,h}(\s) = \frac{1}{Z_{\b,h}}\exp\left(\frac{\beta}{2N_1} \left(\sum\limits_{i=1}^{N_1} \s_i\right)^2+ \langle h,\s\rangle\right).
$$
This representation immediately affords a one dimensional Gaussian model made of a simple regular Gaussian mixture in dimension $N_2 = 1$. Thus,
\bea
G^{\mathrm{CW}}_{\beta,h}(z)&=& \frac{1}{Z_{\b,h}} \sum_{\s \in \{-1,1\}^{N_1}}\exp\parav{-\frac{z^2}{2} + \sqrt{\frac{\b}{N_1}}z\sum_{i=1}^{N_1}\s_i+\sum_{i=1}^{N_1}h_i\s_i}\nn\\
&=&\frac{1}{Z_{\b,h}} \sum_{\s \in \{-1,1\}^{N_1}}\exp\parav{-\frac{z^2}{2}+\sum_{i=1}^{N_1}\log\cosh\parav{\sqrt{\frac{\b}{N_1}}z+h_i}}
\eea
	It is reasonable to ask when is the measure $G^{\mathrm{CW}}_{\beta,h}$ log-concave. The question is non trivial as there is the competition of two effects: $\sum_{i=1}^{N_1}\log\cosh\left(h_i+ \sqrt{\frac{\beta}{N_1}}z\right)$ is always convex, and if $\beta$ is large enough it could overwhelm the concavity of $-\frac{\|z\|^2}{2}$. Under the assumptions that that $h\in\R^{N_1}$ is a random vector with i.i.d. centered components and that the law of $h_1$ has finite variance and bounded density, we find that if the ratio $\b$ is smaller than a given constant then log-concavity holds, which is the main component in the proof of Proposition \ref{prop:CW}.
	\begin{proof}[Proof of Proposition \ref{prop:CW}]
	First we compute for $z \in \R$,
		\be\label{eq:back}
			-\left(\log\left(G^{\mathrm{CW}}_{\beta,h}(z)\right)\right)'' = 1 - \frac{\beta}{N_1}\sum\limits_{i=1}^{N_1}\frac{1}{\cosh^2(h_i+\sqrt{\frac{\beta}{N_1}}z)}\,.
		\ee
Let us put 
$$
F_{N_1}(x) := \frac{1}{N_1}\#\{i\in [N_1] \ : \ h_i \leq x\}\,,\qquad F:=\E[F_{N_1}]\,. 
$$
and introduce the Kolmogorov distance between the two distributions
$$
d_K(F_{N_1},F) :=\sup\limits_{x\in \R}|F_{N_1}(x)-F(x)|\,.
$$ 
We set now the deviation as
\be
\Dev[g]:=\frac{1}{N_1}\sum\limits_{i=1}^{N_1}g(h_i)-\E[g]\,.
\ee
If $g:\R\to \R$ is any continuously differentiable function we have
		\begin{align*}
			\Dev[g] &= \int g(x)(dF_{N_1}(x)-dF(x))\\
			 &= -\int g'(x)(F_{N_1}(x)-F(x))dx \leq d_K(F_{N_1},F)\int |g'(x)|dx,
		\end{align*}
		where the second equality is achieved by integration by parts of the Stieltjes integral.
		Set now
$\ch(x):=\cosh^{-2}(x+\sqrt{\frac{\beta}{N_1}}z)$. We have
$$
			\int\limits_{-\infty}^\infty |\ch'(x)| =\int\limits_{-\infty}^\infty 2\left|\tanh\left(x + \sqrt{\frac{\beta}{N_1}}z\right)\right|\tanh'\left(x + \sqrt{\frac{\beta}{N_1}}z\right)dx
			= 2\int\limits_{-1}^1|y|dy = 2.
$$

Back to \eqref{eq:back}, we write
\bea
\left(\log\left(G^{\mathrm{CW}}_{\beta,h}(z)\right)\right)'' &=&  -1 + \b\E[\ch]+\b\Dev[\ch]\nn\\
&\leq& -1 + \b\E[\ch]+2\b d_K(F_{N_1},F)\,. 
\eea
Let us estimate the expectation on the r.h.s. through direct integration, using that the density is bounded by some constant $L>0$:
		\begin{align*}
			\E[\ch] \leq L\int\limits_{-\infty}^\infty \frac{1}{\cosh^2\left(x + \sqrt{\frac{\beta}{N_1}}z\right)}dx = L\int\limits_{-\infty}^\infty \frac{1}{\cosh^2(y)}dy = 2L\,.
		\end{align*}

Moreover, by the Dvoretzky-Kiefer-Wolfowitz inequality \cite{massart1990tight}, for any $\varepsilon > 0$,
		\begin{equation} \label{eq:DKW}
			\mathbb{P}\left(d_K(F_{N_1},F)\geq \varepsilon\right) \leq 2e^{-2N_1\varepsilon^2}\,. 
		\end{equation}
Therefore, with probability larger than $1-2e^{-\frac{\e^2N_1}{2\b^2}}$ 
\be\label{eq"RHS}
\left(\log\left(G^{\mathrm{CW}}_{\beta,h}(z)\right)\right)''\leq -1 + 2L\b+\e\,. 
\ee
It follows that if the r.h.s. of \eqref{eq"RHS} is negative, then $G^{\mathrm{CW}}_{\beta,h}$ is strongly log-concave. Since it satisfies the Bakry-\'Emery criterion \cite{bakry2014analysis}, we have that with probability larger than $1-2e^{-\frac{\e^2N_1}{2\b^2}}$ 
		$$
		C_{\mathrm{LS}}^{cont}(G^{\mathrm{CW}}_{\beta,h}) \leq \frac{2}{1 - 2L\b-\e}\,.
		$$
		Then Proposition \ref{prop:CW} follows from Theorem \ref{thm:transfer}.
	\end{proof}

\subsection{The Hopfield model with a sub-linear number of patterns}

Now we employ a similar strategy to prove a log-Sobolev inequality for the Hopfield model with an external field. The Gibbs measure reads
\be\label{eq:HamHopSect}
\Gi^{H}_{\b,h}(\s)=\frac{1}{Z_{\b,h}}\exp\parav{\frac\b{2N_1}\sum_{\mu=1}^{N_2}\meanv{\xi^{(\mu)},\s}^2+\meanv{h,\s}}\,. 
\ee
We stress that here we do not shift the covariance matrix by the smallest eigenvalue. As a consequence, $\xi^{(1)},\ldots, \xi^{(N_2)}$ are i.i.d. random vectors of $\R^{N_1}$ with i.i.d. symmetric sub-Gaussian components and unit variance. We take in this section $N_2=o(N_1^{\frac13})$.

The Gaussian model associated with \eqref{eq:HamHopSect} is
\be\label{eq:HamGHopSect}
G^{H}_{\b,h}(z)=\frac{1}{Z_{\b,h}}\exp\parav{-\frac12\|z\|_2+\sum_{i=1}^{N_1}\log\cosh\parav{\sqrt{\frac{\beta}{N_1}}\meanv{\xi^{(i)},z}+h_i}}\,.
\ee

The idea of the proof here is the same as we did for the CW model, just we replace the Dvoretzky-Kiefer-Wolfowitz inequality by concentration of measure. The assumptions on the entries of the field $h$ comes essentially from the following auxiliary lemma. 

\begin{lemma}\label{lemma:f}
	Let $X$ be a symmetric random variable and set
	$$
	f(x):=\E[\tanh^2(X+x)]\,.
	$$
	Assume one of the following holds
	\begin{itemize}
	\item[i)] $X$ is supported on $[-M,M]$, $M$ being the unique positive inflection point of the function $\tanh^2$.
	\item [ii)] $X$ has a symmetric density strictly decreasing on the positive semiaxes (in particular, if $X\sim \mathcal N(0,1)$).
	\end{itemize}   
	Then, $f(x)\geq f(0)$.
	\end{lemma}

\begin{figure}[ht]
  \centering
  \includegraphics[width=0.8\textwidth]{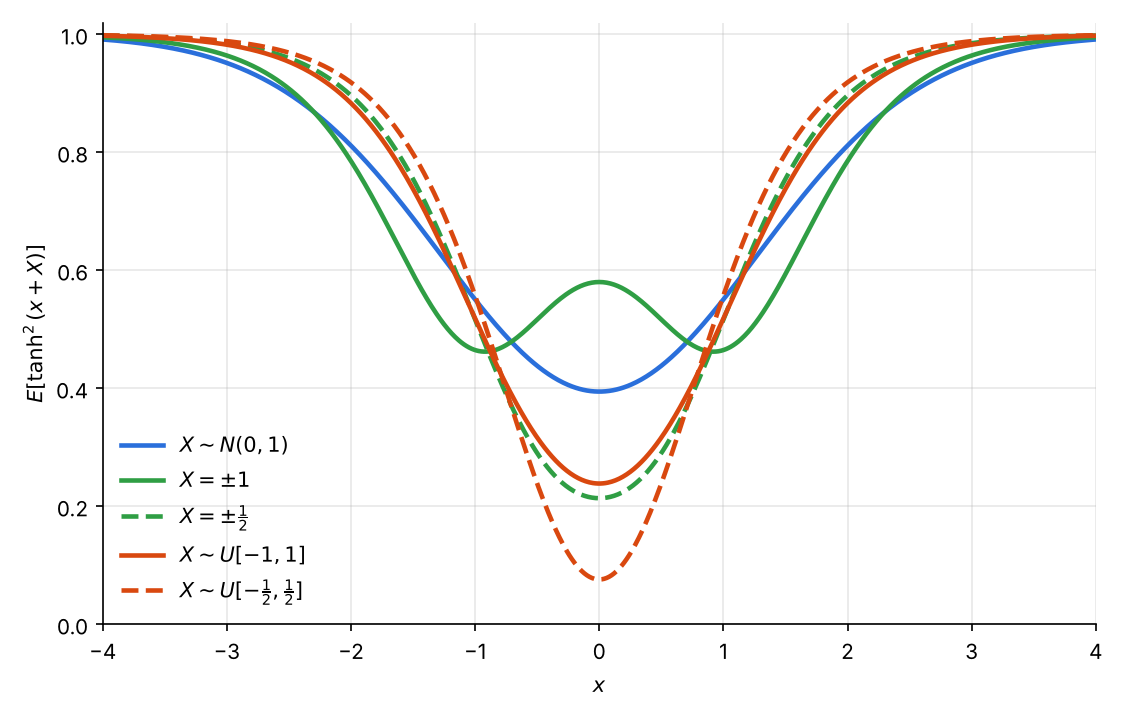}
  \caption{The function $x\mapsto \mathbb{E}[\tanh^2(x+X)]$ for different
  centred laws of $X$: standard Gaussian (blue), symmetric two-valued
  $X=\pm1$ and $X=\pm\frac12$ (green, solid and dashed), and uniform on
  $[-1,1]$ and $[-\frac12,\frac12]$ (orange, solid and dashed). The green line has minimum points at $x=\pm 0.92...$}
  \label{fig:tanh2-five-laws}
\end{figure}
	\begin{proof}
	First we observe that $f$ is even. Indeed,
	$$
	f(x)=\E[\tanh^2(-X+x)]=\E[\tanh^2(X-x)]=f(-x)\,,
	$$
	by the symmetry of the distribution of $X$ and the parity of $\tanh^2$. So to get the assertion it suffices to show that $f'(x)>0$ for all $x>0$. 
	
	Assume first that $X$ is a symmetric random variable supported in $[-M,M]$. Set for brevity $\r(t):=\tanh(t)(1-\tanh^2(t))$. We compute
	\bea
	f'(x)&=&2\E[\r(X+x)]\nn\\
	&=&2\E[1_{\{X\geq0\}}\r(X+x)]+2\E[1_{\{X<0\}}\r(X+x)]\nn\\
	&=&2\E\squarev{1_{\{X\geq0\}}\parav{\r(X+x)-\r(X-x)}}\,. \nn
	\eea
	Note that if $x>M$ then $X-x<0$ that is $-\r(X-x)>0$, hence $f'(x)>0$. Assume now $x\in[0,M]$ and bound
	\be
	f'(x)> 2\E\squarev{1_{\{X\geq x\}}\parav{\r(X+x)-\r(X-x)}}\,. 
	\ee
	We will show now that the r.h.s. is positive because
	\be\label{eq:therefore}
	\r(y+x)-\r(y-x)\geq0\qquad \forall y\in[x,M]\,. 
	\ee
	Indeed, in this interval the function $y\mapsto \r(y-x)$ is increasing from zero to $\r(M-x)$, since would reach its maximum point in $y=M+x>M$. The function $y\mapsto \r(y+x)$ instead is decreasing from $\r(2x)$ to $\r(x+M)$ if $M/2\leq x\leq M$, and if $0\leq x\leq M/2$ it is increasing from $\r(2x)$ to $\r(M)$ and then decreasing up to $\r(M+x)$. In either cases, we would have 
	$\r(y+x)>\r(y-x)$ for all $y\in[x,M]$ if we proved 
	\be\label{eq:rho>}
	\r(x+M)\geq \r(M-x), \quad \forall x\in[0,M]\,.
	\ee
	Clearly in $x=0$ the two functions coincide on the maximal value $\r(M)$. Furthermore, $\r(x+M)$ is decreasing to a value $\r(2M)>0$ with null derivative at zero, while $\r(L-x)$ decreases to zero with strictly negative derivative everywhere. Then \eqref{eq:rho>} and therefore \eqref{eq:therefore} follows. 

Consider finally a generic unimodal distribution, with a symmetric density $\phi$ such that $x\phi'(x)<0$. Again we want to show that $f'>0$ for $x>0$. We start by
$$
f(x)=\int_0^{\infty} \phi(z)(\tanh^2(x+z)+\tanh^2(x-z))dz\,.
$$ 
Moreover,
\bea
\partial_x (\tanh^2(x+z)-\tanh^2(x-z))&=& \partial_x \tanh^2(x+z)+\partial_x\tanh^2(x-z)\nn\\
&=& \partial_z \tanh^2(x+z)-\partial_z\tanh^2(x-z)\nn\\
&=&\partial_z (\tanh^2(x+z)-\tanh^2(x-z))\,.\nn
\eea
Thus, integrating by parts,
\bea
f'(x)&=&\int_0^{\infty} \phi(z)\partial_x(\tanh^2(x+z)+\tanh^2(x-z))dz\nn\\
&=&\int_0^{\infty} \phi(z)\partial_z(\tanh^2(x+z)-\tanh^2(x-z))dz\nn\\
&=&-\int_0^{\infty} \frac{d}{dz}\phi(z)(\tanh^2(x+z)+\tanh^2(x-z))dz>0\,. \nn
\eea
	\end{proof}
	
	\begin{remark}
	Besides the Gaussian distribution, a simple example is the uniform distribution on the interval $[-a,a]$, where we compute explicitly
	$$
	f(x)=1-\frac{\tanh(a+x)+\tanh(a-x)}{2a}\,,
	$$
	a convex function whose minimum is achieved in zero. On the other hand, another explicit computation shows that if $X$ is a symmetric $\pm1$ random variable, then
	$$
	f(x)=\frac12\parav{\tanh^2(x+1)+\tanh^2(x-1)}\,,
	$$
 	and $f(0)\geq f(1)$. 
	\end{remark}

\begin{proof}[Proof of Proposition \ref{prop:Hop}]
We study as before the quadratic form associated with the Hessian (see \eqref{eq:hessiano}), computed in $z\in\R^{N_2}$ on the unitary vector $u$
\be\label{eq:hessian-Hop}
D^2(z,u)=-1+\frac{\beta}{N_1}\sum_{i=1}^{N_1}\Bigl(1-\tanh^2\Bigl(\sqrt{\frac{\beta}{N_1}}\meanv{\xi^{(i)},z}+h_i\Bigr)\Bigr)\meanv{\xi^{(i)},u}^2\,.
\ee
Let us set for brevity
\be
T_i(z):=\Bigl(1-\tanh^2\Bigl(\sqrt{\frac{\beta}{N_1}}\meanv{\xi^{(i)},z}+h_i\Bigr)\Bigr)\,
\ee
and
\be
\D(z;h,\xi):=\frac{1}{N_1}\sum_{i=1}^{N_1} T_i(z)\meanv{\xi^{(i)},u}^2-\E_h\squarev{T_i(z)\meanv{\xi^{(i)},u}^2}\,.\label{eq:defDelta}
\ee
Consider the event
\be\label{eq:defOmega}
\Omega:=\graffav{\xi^{(1)},\ldots, \xi^{(N_1)}, h\,:\, \sup_{z\in\R^{N_2}}|\D(z;\xi,h)|\leq \frac{\ve}{\beta}}\,. 
\ee
We will prove that
\be\label{eq:ProbOmega}
P(\Omega)\geq1- N_1e^{-c \log(N_1)^2}\,. 
\ee
Thus, we can work on the high probability event. We write
\be\label{eq:hessian-HopII}
D^2(z,u)\leq-1+\ve+\frac{\beta}{N_1}\sum_{i=1}^{N_1}\Bigl(1-\E_{h_1}\squarev{\tanh^2\Bigl(\sqrt{\frac{\beta}{N_1}}\meanv{\xi^{(i)},z}+h_1\Bigr)\Bigr)}\meanv{\xi^{(i)},u}^2\,.
\ee

Next, by Lemma \ref{lemma:f},
	\be\label{eq:criX}
	\E_{h_1}\squarev{\tanh^2\Bigl(\sqrt{\frac{\beta}{N_1}}\meanv{\xi^{(i)},z}+h_1\Bigr)}\geq \E_{h_1}[\tanh^2\parav{ h_1}]\qquad\forall z\in\R^{N_2}\,. 
	\ee
	As a last step, as in \eqref{eq:operbound}, we use the bound 
	\be
	\frac{1}{N_1}\sum_{i=1}^{N_1}\meanv{\xi^{(i)},u}^2\leq \l_{\max}.\
	\ee

	To summarise, we have shown that there is an event $\Omega_\e$ of probability larger than $1- N_1e^{-c \log(N_1)^2}$, such that for $\xi^{(1)},\ldots, \xi^{(N_1)}, h\in \Omega$ and for all $z\in \R^{N_2}$ we have
\be\label{eq:HopD}
D^2(z,u)\leq-1+\parav{1-\E_{\bar h}[\tanh^2\parav{\bar h}]}\beta\l_{\max}+ \e\,.
\ee

If the r.h.s. of \eqref{eq:HopD} is negative, then $G^{\mathrm{H}}_{\beta,h}$ is strongly log-concave and again by the Bakry-\'Emery criterion,
		$$
		C_{\mathrm{LS}}^{cont}(G^{\mathrm{H}}_{\beta,h}) \leq \frac{2}{1-\b\l_{\max}\parav{1-\E_{h_1}[\tanh^2\parav{h_1}]}-\e}\,,
		$$
		with probability larger than $\parav{1-N_1e^{-c N_2}}\parav{1-e^{-\frac{c\e^2 N_1}{\parav{1-\E_{\bar h}[\tanh^2\parav{\bar h}]}^2}}}$.
		Then Proposition \ref{prop:Hop} follows from Theorem \ref{thm:transfer}.
		
\

Finally, the proof of \eqref{eq:ProbOmega}. We abbreviate $P_X(\cdot)=P(\cdot|X)$, where $X$ is a collection of r.vs. We work conditionally on $\xi^{(1)},\ldots, \xi^{(N_1)}$. By symmetrisation, (see \cite{gine1984limit} for example)
\be\label{eq:symm}
\E_h\squarev{\sup_{z\in\R^{N_2}} |\Delta(z; h,\xi)|\ \mid\ \xi}\leq 2\E_{h,\ve}\squarev{\sup_{z\in\R^{N_2}}\frac{1}{N_1}\left|\sum_{i=1}^{N_1}\ve_i T_i(z)\meanv{\xi^{(i)},u}^2\right|\ \Big|\ \xi}\,,
\ee
where $\ve_1,\ldots,\ve_{N_1}$ are i.i.d. symmetric $\pm1$ Rademacher r.vs, independent of everything else. The function $x\mapsto \sum_{i=1}^{N_1}x_i\ve_i T_i$ is convex, so it takes its maximum at the boundary. Therefore,
\bea
&&\E_{h,\ve}\left[\sup_{z\in\R^{N_2}}\frac{1}{N_1}\absv{\sum_{i=1}^{N_1}\ve_i T_i(z)\meanv{\xi^{(i)},u}^2}\ \Big|\ \xi\right]\nn\\
&\leq& \E_{h,\ve}\left[\sup_{z\in\R^{N_2}}\parav{\max_{i\in[N_1]} \meanv{\xi^{(i)},u}^2} \absv{\sum_{i=1}^{N_1}\frac{\ve_i T_i(z)}{N_1}}\ \Big|\  \xi\right]\,.\nn 
\eea
For all $u\in S^{N_2-1}$,
\be
\max_{i\in[N_1]} \meanv{\xi^{(i)},u}^2\leq \max_{i\in[N_1]}\|\xi^{(i)}\|_2^2 \|u\|^2 =  \max_{i\in[N_1]}\|\xi^{(i)}\|_2^2\,. 
\ee
Thanks to our assumption on the patterns, for every $t\geq 1$
\be\label{eq:grazie}
\mathbb{P}\parav{\max_{i\in[N_1]}\|\xi^{(i)}\|_2^2\geq tN_2}\leq N_1e^{-ctN_2}\,. 
\ee
Thus, on the event in \eqref{eq:grazie}, 
\bea
\text{r.h.s. of }\eqref{eq:symm}&\leq& tN_2 \E_{h,\ve}\left[\sup_{z\in\R^{N_2}}\absv{\sum_{i=1}^{N_1}\frac{\ve_i T_i(z)}{N_1}}\right].\nn
\eea
This is now a suprema of an empirical process, and so bounding it is a standard procedure.  We use that the covering number of the class of function
$$
\graffav{1-\tanh^2(\meanv{\xi,z}+h)}_{z\in\R^{N_2}}
$$
(as $x\mapsto 1-\tanh^2x$ is bounded, increasing and Lipschitz) grows exponentially with $N_2$ (for instance, combine \cite[Theorem 9.4, Theorem 9.5, Lemma 16.3]{EPbook}). Thus, applying the bound on the covering numbers, and using Dudley's inequality,
$$
\E_{\ve}\left[
\sup_{z\in\mathbb{R}^{N_2}}
\left|\frac{1}{N_1}\sum_{i=1}^{N_1}\varepsilon_i T_i(z)\right|
\right]
\leq \frac{C'}{\sqrt{N_1}}\int_0^1\sqrt{N_2\log\left(\frac{C''}{s}\right)} ds \leq C\sqrt{\frac{N_2}{N_1}},
$$
where $C,C',C''>0$ are some absolute constants.
Hence, restricting to patterns satisfying \eqref{eq:grazie},
$$\E_{h,\eps}\squarev{\sup_{z\in\R^{N_2}} |\Delta(z; h,\xi)|}\leq Ct\sqrt{\frac{N_2^3}{N_1}}.$$ 
We will now apply McDiarmid's inequality to bound the probability. Note that the value of $\xi$ is fixed and arbitrary under the restriction, and so we only need to understand the influence of $h$. However, changing $h_i$ changes only the $i^{th}$ summand in $\Delta(z; h,\xi)$.
Since $0\leq T_i(z)\leq 1$, this changes $\sup_z|\Delta(z;h,\xi)|$
by at most $\frac{\langle\xi^{(i)},u\rangle^2}{N_1}\leq \frac{tN_2}{N_1}$, as above. Hence, McDiarmid's inequality then gives, for $s \geq 1$,
$$
\mathbb {P}\left(
\sup_z|\Delta(z;h,\xi)|\geq Ct\sqrt{\frac{N^3_2}{N_1}}+s\right)
\leq \exp\left(-2\frac{N_1}{N_2^2}\frac{s^2}{t^2}\right).
$$
Finally, choose $t = 1 + \frac{\log(N_1)^2}{N_2}$ and $s = \frac{\e}{2\beta}$. Since $N_2^3 = o\left(\frac{N_1}{\log(N_1)^2}\right)$, we get that for large enough $N_1$, $Ct\sqrt{\frac{N^3_2}{N_1}}+s \leq \frac{\eps}{\b}$.  On the other hand, both the above probability and the one in \eqref{eq:grazie} are bounded from above by $N_1e^{-\log(N_1)^2}$.
\end{proof}
	
%
%
%
%
%
%

\section{Increasing propagation of chaos}\label{section:chaos}

	In this section we prove Theorem \ref{thm:propagation} and Proposition \ref{prop:chaos}. 
	First of all, we will need the following well-known consequence of the Poincar\'e inequality.
	\begin{lemma}\label{lem:lipsconc}
		Let $\mathscr{G}$ be a probability measure on $\{-1,1\}^{N_1}$ and suppose that $$C^{disc}_{\mathrm{GD-P}}(\mathscr{G})=C <\infty\,.$$ 
		Let $g:\{-1,1\}^{N_1}\to \R$ satisfy 
		$|g(\sigma)- g(\sigma')| \leq \delta$, for every $\sigma,\sigma'\in \{-1,1\}^{N_1}$ which only differ in a single coordinate. Then,
		for $0\leq t< \sqrt{\frac{1}{CN_1\delta^2}}$,
		$$\E\left[e^{t(g-\E_{\mathscr{G}}[g])}\right] \leq \frac{1+\sqrt{N_1C}\delta t}{1-\sqrt{N_1C}\delta t}.$$
	\end{lemma}
	\begin{proof}
		The claim is a special case of \cite[Proposition 2.13]{ledoux1999concentration}, for which we now verify the conditions hold. Let $g:\{-1,1\}^{N_1}\to \R$ and consider $F = e^\frac{g}{2}$. Recall the Dirichlet form of Glauber dynamics from \eqref{eq:Diri-Glauber} and set
		$$\eta_i(\s) = \frac{\mathscr{G}(F_i\s)}{\mathscr{G}(F_i\s) + \mathscr{G}(\s)}.$$ 
		Then, using the Poincar\'e inequality for Glauber dynamics,
		\begin{align*}
			\E_\mathscr{G}\left[e^{g}\right]-\E_\mathscr{G}\left[e^\frac{g}{2}\right]^2&=\Var_{\mathscr{G}}(F)\leq C\mathcal{E}^{\mathrm{GD}}_{\mathscr{G}}(F,F)\\
			&=C\sum\limits_{i=1}^{N_1}\E_\mathscr{G}\left[\left(e^{\frac{g(\s)}{2}}-e^{\frac{g(F_i\s)}{2}}\right)^2\eta_i(\s)\right]\\
			&\leq C\sum\limits_{i=1}^{N_1}\E_\mathscr{G}\left[(g(\s)-g(F_i\s))^2\left(e^{g(\s)}+e^{g(F_i\s)}\right)\eta_i(\s)\right]\\
			&\leq CN_1N(g)^2\E_\mathscr{G}\left[e^{g(\sigma)}\right],
		\end{align*}
		where $N(g):=\max\limits_{\s\sim \s'}\left|g(\s')-g(\s)\right|$, and where we used that, by definition of $\eta_i$, $\E_\mathscr{G}\left[e^{g(F_i\s)}\eta_i(\s)\right] =\E_\mathscr{G}\left[e^{g(\s)}\eta_i(\s)\right]$, and that $\eta_i\leq 1$. The first inequality above follows from
		\begin{align*}
			\left(e^{\frac{g(\s)}{2}}-e^{\frac{g(F_i\s)}{2}}\right)^2&=\left(\frac{e^{\frac{g(\s)}{2}}-e^{\frac{g(F_i\s)}{2}}}{e^{\frac{g(\s)}{2}}+e^{\frac{g(F_i\s)}{2}}}\right)^2\left(e^{\frac{g(\s)}{2}} + e^{\frac{g(F_i\s)}{2}}\right)^2\\
			 &= \tanh^2\left(\frac{g(\s)-g(F_i\s)}{2}\right)\left(e^{\frac{g(\s)}{2}} + e^{\frac{g(F_i\s)}{2}}\right)^2\\
			 &\leq \frac{1}{2}(g(\s)-g(F_i\s))^2\left(e^{g(\s)} + e^{g(F_i\s)}\right).
		\end{align*}
		Finally, if $\delta$ is as in the claim,  $N(g)\leq \delta.$ Hence the bound follows from \cite[Propostion 2.13]{ledoux1999concentration} (see also the discussion after the proposition for the exact expression of the constant).
	\end{proof}
	Using the concentration of Lipschitz function we can now establish the propagation of chaos.
	Recall the overlap function $R:\{-1,1\}^{N_1}\times \{-1,1\}^{N_1}\to [-1,1]$, defined by
		$$R(\s,\bar{\s}) = \frac{1}{N_1}\sum\limits_{i=1}^{N_1}\s_i\bar{\s}_i.$$
	\begin{proof}[Proof of Theorem \ref{thm:propagation}]
		Assume that $C^{disc}_{\mathrm{GD-P}}(\mathscr{G}_{\b,0})\leq C$ for some $C>0$ and for every $N_1$. Let $\s,\bar{\s}\sim \mathscr{G}_{\b,0}$ be two ~~independent copies. That is $(\s,\bar{\s})\sim \mathscr{G}_{\b,0}\otimes \mathscr{G}_{\b,0}$, and by tensorisation $ C^{disc}_{\mathrm{GD-P}}(\mathscr{G}_{\b,0}\otimes\mathscr{G}_{\b,0}) \leq C$, for some $C>0$. 
		Clearly we have that if the pair $(\s',\bar{\s}')$ is obtained from $(\s,\bar{\s})$ by flipping a single spin, then
		$$|R(\s,\bar{\s})-R(\s',\bar{\s}')|\leq\frac{2}{N_1}.$$ 
		Thus, Lemma \ref{lem:lipsconc} (with $\d=2>N_1$) and the above observation imply for $0\leq t< \frac{1}{2}\sqrt{\frac{N_1}{2C}}$,
	\begin{equation} \label{eq:MGF}
		\E_{\mathscr{G}_{\b,0}\otimes\mathscr{G}_{\b,0}}\left[e^{tR}\right]\leq\frac{1+2t\sqrt{\frac{2C}{N_1}}}{1-2t\sqrt{\frac{2C}{N_1}}},
	\end{equation}
		where we have also used $\E_{\mathscr{G}_{\b,0}\otimes\mathscr{G}_{\b,0}}[R]=0$, since by assumption $\mathscr G_{\b,0}$ is symmetric (see \eqref{eq:symmetry}). On the other hand, for the $\chi^2$ distance
		\begin{align*}
			\chi^2(\mathscr{G}^k||\zeta^{\otimes k}) &= \sum\limits_{\s  \in \{-1,1\}^k} \frac{(\mathscr{G}^k(\s) - \zeta^{\otimes k}(\s))^2}{\zeta^{\otimes k}(\s)} = 2^k\sum\limits_{\s  \in \{-1,1\}^k}\left( \mathscr{G}^k(\s)^2 - \frac{\mathscr{G}^k(\s)}{2^{k-1}} + \frac{1}{4^{k}}\right)\\
			&=2^k\sum\limits_{\s  \in \{-1,1\}^k} \mathscr{G}^k(\s)^2 -1 = 2^k\mathbb{P}\left(\s_{[k]} = \bar{\s}_{[k]}\right) - 1, 
		\end{align*}
		where we write $\s_{[k]} = (\s_1,\dots, \s_k)$ and similarly for the independent copy $\bar{\s}$. Moreover, if $S \subset [N_1]$, we shall write $\s_{S}$ for the sub-vector of coordinates in $S$. Let $S\subset [N_1]$ be a random subset, chosen uniformly from subsets of size $k$. Also write  $M =\{i\in[N_1] | \sigma_i = \bar{\sigma_i}\}$ and note that $|M| = \frac{N_1}{2}(1+R(\s,\bar{\s}))$.
		
		Since we assumed that $J$ has a permutation invariant law, we have 
		\begin{align} \label{eq:chiexp}
		2^k\E_J\left[\mathbb{P}\left(\s_{[k]} = \bar{\s}_{[k]}\right)\right] &= 2^k\E_J\left[\mathbb{P}\left(\s_{S} = \bar{\s}_{S}\right)\right]
		 = 2^k\E_J\left[\mathbb{P}(S\subset M)\right] \nonumber\\ &= \frac{2^k}{\binom{N_1}{k}}\E_J\left[\E\left[\binom{|M|}{k}\right]\right] \leq \E_J\left[\E\left[\left(\frac{2|M|}{N_1}\right)^k\right]\right] \nonumber\\
		 & = \E_J\left[\E\left[(1+R(\s,\bar{\s}))^k\right]\right]\,. 
		\end{align}
		Now, if $k = o(\sqrt{N_1})$ we apply \eqref{eq:MGF} and obtain
	\begin{align}\label{eq:chiupperbound}
			\E_J\left[\chi^2(\mathscr{G}^k||\zeta^{\otimes k})\right] &\leq \E_J\left[\E\left[(1+R(\s,\bar{\s}))^k\right]\right]-1 \leq \E_J\left[\E\left[e^{kR(\s,\bar{\s})}\right]\right]-1\nonumber\\
			&\leq \frac{1+2k\sqrt{\frac{2C}{N_1}}}{1-2k\sqrt{\frac{2C}{N_1}}}-1\xrightarrow{N_1\to \infty} 0.
	\end{align}
	The proof now concludes, since $\mathrm{TV}(\mathscr{G}^k,\zeta^{\otimes k})^2\leq \chi^2(\mathscr{G}^k||\zeta^{\otimes k})$.
	\end{proof}
	\begin{proof}[Proof of Proposition \ref{prop:chaos}]
		Recall the variational characterization of the chi-squared distance, according to which, for every measurable function $g$,
		$$\chi^2\left(\mathscr{G}^k||\zeta^{\otimes k}\right) \geq \frac{\left(\E_{\mathscr{G}^k}\left[g\right] - \E_{\zeta^{\otimes k}}\left[g\right]\right)^2}{\Var_{\zeta^{\otimes k}}\left(g\right)}.$$
		Choose now $g(\s) = \sum\limits_{i <j} \E_{\mathscr{G}^k}\left[\s_i\s_j\right]\s_i\s_j.$ Since $\zeta^{\otimes k}$ is a product measure, we have $\E_{\zeta^{\otimes k}}\left[g\right] = 0$, and furthermore
		$$\E_{\mathscr{G}^k}\left[g\right] =\sum\limits_{i< j\in[k]} \E_{\mathscr{G}^k}\left[\s_i\s_j\right]^2 = \Var_{\zeta^{\otimes k}}\left(g\right).$$
		It follows that 
		$$\chi^2\left(\mathscr{G}^k||\zeta^{\otimes k}\right) \geq \sum\limits_{i < j \in[k]} \E_{\mathscr{G}^k}\left[\s_i\s_j\right]^2.$$
		Averaging over $J$, and using the invariance property of $J$ we arrive at
		\begin{align*}
		\E_J\left[\chi^2\left(\mathscr{G}^k||\zeta^{\otimes k}\right)\right] &\geq\binom{k}{2} \E_J\left[\E_{\mathscr{G}^k}\left[\s_1\s_2\right]^2\right]= \frac{\binom{k}{2}}{\binom{N_1}{2}}\sum\limits_{i < j \in [N_1]} \E_J\left[\E_{\mathscr{G}}\left[\s_i\s_j\right]^2\right]\\
		  &=\frac{\binom{k}{2}}{\binom{N_1}{2}}\sum\limits_{i < j \in [N_1]} \E_J\left[\E_{\mathscr{G}}\left[\s_i\s_j\right]\E_{\mathscr{G}}\left[\bar{\s}_i\bar\s_j\right]\right]\\
		  &=\frac{\binom{k}{2}}{2\binom{N_1}{2}}\left(\sum\limits_{i,j \in [N_1]} \E_J\left[\E_{\mathscr{G}}\left[\s_i\s_j\right]\E_{\mathscr{G}}\left[\bar{\s}_i\bar\s_j\right]\right] - \sum\limits_{i=1}^{N_1}\E_{\mathscr{G}}[\s_i^2]\E_{\mathscr{G}}[\bar{\s}_i^2]\right)\\
		  &\geq \frac{k^2}{4}\left(\E_J\left[\E_{\mathscr{G}\otimes \mathscr{G}}[R^2]\right] - \frac{1}{N_1}\right),
		\end{align*}
		where $R$ is as in the proof of Theorem \ref{thm:propagation}. By assumption we have
		$$\liminf\limits_{N_1\to \infty}k^2\left(\E_J\left[\E_{\mathscr{G}\otimes \mathscr{G}}[R^2]\right] - \frac{1}{N_1}\right) \geq c^2\left(\liminf\limits_{N_1\to \infty} N_1\E_J\left[\E_{\mathscr{G}\otimes \mathscr{G}}[R^2]\right] -1\right) > 0,$$
		from which we conclude.
		\end{proof}

		We finish by establishing the specific result for the Hopfield model with Rademacher patterns. This follows from a result on Talagrand, directly bounding the moment generating function of the overlap.
		\begin{proof}[Proof of Proposition \ref{prop:rademacherchaos}]
			Starting from the bound in \eqref{eq:chiexp} we have
			$$	\E_J\left[\chi^2(\mathscr{G}^k||\zeta^{\otimes k})\right] \leq \E_J\left[\E\left[e^{kR(\s,\bar{\s})}\right]\right]-1,$$
			where $\mathscr{G}=\mathscr{G}^H_{\b,0}$ is the Hopfield measure on $\{-1,1\}^{N_1}$. Notice that, since $h = 0$, the law  of the overlap $R(\s,\bar{\s})$ is symmetric in its argument, and so for any constant $M > 0$
			\begin{align*} \label{eq:symmetrybound}
			\E_J\left[\E\left[e^{kR(\s,\bar{\s})}\right]\right] &= \E_J\left[\E\left[\cosh(kR(\s,\bar{\s}))\right]\right] \leq  \E_J\left[\E\left[e^{\frac{1}{2}k^2R^2(\s,\bar{\s})}\right]\right]\nonumber\\
			&= \E_J\left[\E\left[e^{\frac{1}{2}\frac{Mk^2}{N_1}\frac{N_1}{M}R^2(\s,\bar{\s})}\right]\right] \leq \E_J\left[\E\left[e^{\frac{1}{2}\frac{N_1}{M}R^2(\s,\bar{\s})}\right]\right]^{\frac{Mk^2}{N_1}}.
			\end{align*}
			The first inequality is $\cosh(x) \leq e^{\frac{1}{2}x^2}$, and the second holds for large enough $N_1$ by Jensen's inequality, since $\frac{Mk^2}{N_1}< 1$.
			In \cite[Theorem 1.2]{talahop} Talagrand showed that, as long as $\beta(1+\sqrt{\alpha}) <1$, there exists a constant $M(\alpha,\beta)$ depending only on $\alpha$ and $\beta$, such that if $R$ is the overlap of the Hopfield model
			$$\E_J\left[\E\left[e^{\frac{1}{2}\frac{N_1}{M(\alpha,\beta)}R^2(\s,\bar{\s})}\right]\right] \leq M(\alpha,\beta).$$
			Combining the above and using $k^2 = o(N_1)$, we get
			$$\E_J\left[\chi^2(\mathscr{G}^k||\zeta^{\otimes k})\right] \leq M(\alpha,\beta)^{\frac{M(\alpha,\beta)k^2}{N_1}} - 1\xrightarrow{N_1\to \infty} 0\,,$$
			which gives propagation of chaos.
			\end{proof}

\bibliographystyle{plain}
\bibliography{bib}{}
\end{document}